\documentclass[11pt,twoside]{amsart}

\usepackage[T1]{fontenc}
\usepackage[utf8]{inputenc}
\usepackage{lmodern}
\usepackage[normalem]{ulem}
\usepackage[letterpaper,margin=1in]{geometry}
\usepackage{amsmath,amssymb,amsthm,mathtools}
\usepackage{microtype}
\usepackage{xcolor}
\usepackage[hypertexnames=false,colorlinks=true,linkcolor=blue!50!black,citecolor=blue!50!black,urlcolor=blue!60!black]{hyperref}
\hypersetup{pdftitle={The Peres--Schlag projection problem and Kakeya maximal estimates}}

\numberwithin{equation}{section}
\newtheorem{theorem}{Theorem}[section]
\newtheorem{proposition}[theorem]{Proposition}
\newtheorem{lemma}[theorem]{Lemma}
\newtheorem{corollary}[theorem]{Corollary}
\newtheorem*{thm*}{Theorem}
\theoremstyle{remark}
\newtheorem*{conjecture*}{\textbf{Conjecture}}
\newtheorem{remark}[theorem]{Remark}
\theoremstyle{definition}
\newtheorem{definition}[theorem]{Definition}
\newtheorem{example}[theorem]{Example}

\newcommand{\R}{\mathbb R}
\newcommand{\Q}{\mathbb Q}
\newcommand{\Leb}{\mathcal L}
\newcommand{\Bad}{\mathcal E}

\newcommand{\Sph}{\mathbb S}
\newcommand{\HH}{\mathcal H}
\newcommand{\spt}{\operatorname{supp}}
\newcommand{\dist}{\operatorname{dist}}
\newcommand{\interior}{\operatorname{int}}
\newcommand{\dimH}{\dim_{\mathrm H}}
\newcommand{\norm}[1]{\left\lVert #1\right\rVert}
\newcommand{\Kak}{\mathcal K}
\newcommand{\X}{\mathcal X}
\newcommand{\restr}{\mathbin{\vrule height 1.6ex depth 0pt width 0.13ex\vrule height 0.13ex depth 0pt width 1.3ex}}
\allowdisplaybreaks[2]

\newcommand{\proofstep}[2]{\par\medskip\noindent\textbf{Step~#1: #2.}\enspace\ignorespaces}

\newcommand{\mA}{\mathbf{A}}
\newcommand{\mB}{\mathbf{B}}
\newcommand{\mC}{\mathbf{C}}
\newcommand{\mX}{\mathbf{X}}
\newcommand{\mY}{\mathbf{Y}}

\title[The Peres--Schlag projection problem]{The Peres--Schlag projection problem\protect\\ and Kakeya maximal estimates}

\author{Guo-Dong Hong} 
\address{Department of Mathematics, California Institute of Technology, Pasadena, CA 91125,
USA}
\email{ghong@caltech.edu}

\author{Chong-Wei Liang}
\address{Department of Mathematics, National Taiwan University, Taiwan.}
\email{d10221001@ntu.edu.tw}

\author{Chun-Yen Shen} 
\address{Department of Mathematics, National Taiwan University, Taiwan.}
\email{cyshen@math.ntu.edu.tw}


\begin{document}

\begin{abstract}
Let $n\geq3$ and $1\le l\le n-2$. Peres and Schlag proved that if a Borel set $E\subset\R^n$ satisfies $\dimH E>2l$, then the orthogonal projection of $E$ onto almost every $l$-dimensional subspace has nonempty interior. Assuming the sharp Kakeya maximal estimate in $\R^{l+1}$, we show that the threshold $2l$ can be replaced by $l+1$. More precisely, if $\dimH E=s>l+1$, then the set of $l$-dimensional subspaces onto which $E$ projects with empty interior has Hausdorff dimension at most $l(n-l)+l+1-s$, which is less than the dimension $l(n-l)$ of the Grassmannian. We also show that this bound is sharp by constructing, for every $l+1<s\le n$, a compact set of Hausdorff dimension $s$ that gives a matching lower bound; this construction is unconditional.
\end{abstract}

\maketitle
\markboth{THE PERES--SCHLAG PROJECTION PROBLEM}{THE PERES--SCHLAG PROJECTION PROBLEM}

\section{Introduction}
The classical Marstrand--Mattila theorem relates the Hausdorff dimension of a set to the size of its orthogonal projections. To state it, let $1\le l<n$ be integers, let $G(n,l)$ be the Grassmannian of $l$-dimensional linear subspaces of $\R^n$, equipped with its orthogonally invariant probability measure $\gamma_{n,l}$, and, for each $V\in G(n,l)$, let $\Pi_V\colon\R^n\to V$ denote the orthogonal projection onto $V$. Then every Borel set $E\subset\R^n$ with $\dimH E>l$ satisfies
\begin{equation}\label{Marstrand--Mattila}
 \HH^l(\Pi_V(E))>0
\end{equation}
for $\gamma_{n,l}$-almost every $V\in G(n,l)$.
This result goes back to Marstrand~\cite{MR0063439},
Kaufman~\cite{MR0248779}, and Mattila~\cite{MR0409774};
see also~\cite{MR3558147,MR3617376}.

In this paper, we study when these projections also have nonempty interior. Since a set of positive Lebesgue measure need not contain an open set, this does not follow from the Marstrand--Mattila theorem. For a Borel set $E\subset\R^n$, let
\begin{equation}\label{eq:exceptional-set}
 \Bad_l(E)
 :=\{V\in G(n,l):\interior_V\Pi_V(E)=\varnothing\}
\end{equation}
be the set of $l$-dimensional subspaces onto which $E$ projects with empty interior, where $\interior_V A$ denotes the interior of $A\subset V$ relative to $V$. We simply call $\Bad_l(E)$ \emph{the exceptional set of $E$}. In these terms, we study the Hausdorff dimension of $\Bad_l(E)$, which is a more refined question than asking when $\Bad_l(E)$ has $\gamma_{n,l}$-measure zero. In this context, Peres and Schlag \cite{MR1749437} made a fundamental contribution to the theory of smoothness of projections of measures and the dimension of exceptional sets. In particular, they proved the following bound \cite[Corollary~6.2]{MR1749437}; see also \cite[Corollary~5.12(c)]{MR3617376}.

\begin{thm*}
Let $1\le l<n$ and let $E\subset\R^n$ be a Borel set with $\dimH E=s>2l$. Then
\begin{align}\label{Peres--Schlag}
 \dimH\Bad_l(E)\le l(n-l)+2l-s.
\end{align}
\end{thm*}

Since $l(n-l)$ is the dimension of $G(n,l)$, the Peres--Schlag theorem above implies that $\Pi_V(E)$ has nonempty interior for $\gamma_{n,l}$-almost every $V\in G(n,l)$ whenever $\dimH E>2l$. It is known that the threshold $2l$ cannot be lowered for $l=1$ \cite[Example~11.5]{MR3617376}. For $l\ge2$, Peres and Schlag \cite[Section~9.2]{MR1749437} asked whether $2l$ can be replaced by a smaller threshold, and this question, which we call the Peres--Schlag projection problem, has remained open. Mattila \cite[Problem~8]{MR2044636} formulated it quantitatively: for $n\ge3$ and $1\le l<n$, determine the smallest number $c(n,l)$ such that every Borel set $E\subset\R^n$ with $\dimH E>c(n,l)$ satisfies $\interior_V\Pi_V(E)\neq\varnothing$ for $\gamma_{n,l}$-almost every $V\in G(n,l)$.

In our previous work~\cite{HLS}, we showed that the finite-field analogue of the Peres--Schlag projection problem has the sharp threshold $l+1$, which suggests the same threshold in Euclidean space. In $\R^n$, we showed that $c(n,l)\ge l+1$ \cite[Proposition~1.9]{HLS}, and we improved the upper bound $c(n,l)\le2l$ for some $(n,l)$, though not to $l+1$. This led us to propose the following conjecture in~\cite[Conjecture~1.8]{HLS}, which we state in its nontrivial range.
\begin{conjecture*}
Let $n\ge4$ and $2\le l\le n-2$, and let $E\subset\R^n$ be a Borel set. If $\dimH E>l+1$, then $\interior_V\Pi_V(E)\neq\varnothing$ for $\gamma_{n,l}$-almost every $V\in G(n,l)$.
\end{conjecture*}

The Peres--Schlag projection problem is closely related to Kakeya-type questions. Peres and Schlag \cite[Section~6]{MR1749437} already observed a connection with Besicovitch-type sets \cite{MR0553579}, and pointed out that Bourgain's results \cite{MR1097257}, which rely on Kakeya-type maximal estimates, suggest that the threshold $2l$ is not optimal for $l\ge2$. Following Bourgain, we used Kakeya maximal estimates to study this problem in our previous work~\cite{HLS}. In this paper, we continue this approach and overcome the obstacle in our previous argument, so that the sharp Kakeya maximal estimate leads to the threshold $l+1$.

We now state the Kakeya maximal estimate used in this paper. For $d\ge2$ and $0<\delta\le1$, the Kakeya maximal function of a locally integrable function $g$ on $\R^d$ is defined by
\[
 \Kak_\delta g(e)=\sup_T\frac{1}{\Leb^d(T)}\int_T|g(x)|\,dx,
\]
where $e\in\Sph^{d-1}$ and the supremum is over all tubes $T=T(e)\subset\R^d$ of length $1$ and radius $\delta$ whose axis is parallel to $e$. We write $\sigma_{d-1}$ for the normalized surface measure on $\Sph^{d-1}$; all $L^p(\Sph^{d-1})$ norms are taken with respect to $\sigma_{d-1}$. We say that the sharp Kakeya maximal estimate holds in dimension $d$ if, for every $\varepsilon>0$, there is a constant $C_{d,\varepsilon}$ such that
\begin{equation}\label{eq:kakeya}
 \norm{\Kak_\delta g}_{L^d(\Sph^{d-1})}
 \le C_{d,\varepsilon}
 \delta^{-\varepsilon}\norm g_{L^d(\R^d)},
\end{equation}
for all $g\in L^d(\R^d)$ and $0<\delta\leq1$.
For $d=2$, \eqref{eq:kakeya} follows from the planar
Kakeya maximal estimate of C\'ordoba~\cite{MR0447949}. For $d\ge3$, \eqref{eq:kakeya} is the Kakeya maximal conjecture; see \cite{BorgesEtAl,MR4521046,MR3868003,MR4201413,MR1363209} for partial results. The recent preprint by OpenAI \cite{OAI} presents a proof of the local smoothing conjecture in all dimensions, and the logarithmic Kakeya estimate stated in \cite[Corollary~9.1]{OAI} implies \eqref{eq:kakeya}.

Under the sharp Kakeya maximal estimate in dimension $l+1$, our first main result replaces the threshold $2l$ in the Peres--Schlag theorem by $l+1$ and improves the bound on the exceptional set accordingly.

\begin{theorem}\label{thm:exceptional}
Let $n\geq3$ and $1\le l\le n-2$, and assume that \eqref{eq:kakeya} holds in dimension $l+1$. Let $E\subset\R^n$ be a Borel set with $\dimH E=s>l+1$. Then
\begin{align*}
 \dimH\Bad_l(E)\le l(n-l)+l+1-s.
\end{align*}
\end{theorem}

For $l=1$, the bound in Theorem~\ref{thm:exceptional} is the same as the Peres--Schlag bound \eqref{Peres--Schlag}, so the new cases are $2\le l\le n-2$. As with the Peres--Schlag theorem, our bound is less than $l(n-l)$ since $s>l+1$, so we immediately obtain the following application, which proves the conjecture above under \eqref{eq:kakeya} in dimension $l+1$ and, together with the lower bound $c(n,l)\ge l+1$ from \cite[Proposition~1.9]{HLS}, gives $c(n,l)=l+1$ for $2\le l\le n-2$.

\begin{corollary}\label{thm:main}
Let $n\geq3$ and $1\le l\le n-2$, and assume that \eqref{eq:kakeya} holds in dimension $l+1$. If $E\subset\R^n$ is a Borel set with $\dimH E>l+1$, then $\Pi_V(E)$ has nonempty interior in $V$ for $\gamma_{n,l}$-almost every $V\in G(n,l)$.
\end{corollary}

\begin{remark}\label{rem:4-2}
For simplicity, we state and prove Theorem~\ref{thm:exceptional} only under the sharp Kakeya maximal estimate \eqref{eq:kakeya}. The same argument applies with the partial results on the Kakeya maximal conjecture mentioned above; it then improves the results of \cite{HLS} that rely on these partial results, and also gives exceptional-set estimates. Indeed, \eqref{eq:kakeya} enters our argument only through Lemma~\ref{lem:maximal-line}. Suppose instead that, for some $p\ge2$ and $\beta\ge0$, \eqref{eq:kakeya} holds in dimension $l+1$ with $L^p$ norms in place of $L^{l+1}$ norms and with $\delta^{-\beta-\varepsilon}$ in place of $\delta^{-\varepsilon}$. Then the only new loss in the proof is an extra factor $2^{jp\beta}$ in \eqref{eq:bounded-plane-estimate}, and we obtain
\[
 \dimH\Bad_l(E)\le l(n-l)+l+1+p\beta-s
\]
for every Borel set $E\subset\R^n$ with $\dimH E=s>l+1+p\beta$. For example, consider $(n,l)=(4,2)$, where the hypothesis $\dimH E>2l=4$ of the Peres--Schlag theorem is never satisfied. Using Wolff's three-dimensional Kakeya maximal estimate \cite{MR1363209}, we showed in \cite[Corollary~1.7]{HLS} that, for every Borel set $E\subset\R^4$ with $\dimH E>11/3$, the projection $\Pi_V(E)$ has nonempty interior in $V$ for $\gamma_{4,2}$-almost every $V\in G(4,2)$. Wolff's estimate implies the variant of \eqref{eq:kakeya} above in dimension $3$ with $p=5/2$ and $\beta=1/5$. Since $p\beta=1/2$, the bound above becomes
\[
 \dimH\Bad_2(E)\le{15}/{2}-s
\]
for every Borel set $E\subset\R^4$ with $\dimH E=s>7/2$. In particular, the threshold improves from $11/3$ to $7/2$.
\end{remark}

We now turn to the sharpness of the bound in Theorem~\ref{thm:exceptional}. Our second main result, which is unconditional, shows that this bound cannot be improved for any $l+1<s\le n$. Hence, whenever \eqref{eq:kakeya} holds in dimension $l+1$, the largest possible dimension of $\Bad_l(E)$ for Borel sets $E\subset\R^n$ with $\dimH E=s$ is $l(n-l)+l+1-s$.

\begin{theorem}\label{thm:sharpness}
Let $n\geq3$, $1\le l\le n-2$ and $l+1<s\le n$. Then there exists a compact set $E\subset\R^n$ with $\dimH E=s$ such that
\[
 \dimH\Bad_l(E)\ge l(n-l)+l+1-s.
\]
\end{theorem}

In the discussion after \cite[Corollary~5.12]{MR3617376}, Mattila leaves open whether the exceptional-set bound \eqref{Peres--Schlag} is sharp. Theorems~\ref{thm:exceptional} and~\ref{thm:sharpness} together answer this question. For $l=1$, \eqref{Peres--Schlag} is sharp for every $2<s\le n$, since it agrees with the lower bound in Theorem~\ref{thm:sharpness}. For $l\ge2$, it is not sharp if \eqref{eq:kakeya} holds in dimension $l+1$, since Theorem~\ref{thm:exceptional} then gives a smaller bound, which is itself sharp by Theorem~\ref{thm:sharpness}.

When $s$ is an integer, the lower bound in Theorem~\ref{thm:sharpness} can be derived from Mattila's example \cite[Example~11.5]{MR3617376} by taking its product with a cube; see Example~\ref{ex:integer}. However, this direct extension does not work for noninteger $s$, which is the main case of Theorem~\ref{thm:sharpness}. For such $s$, we start instead from the construction in \cite[Example~5.13]{MR3617376}, which shows that Falconer's bound \cite{MR0673510} for projections of Lebesgue measure zero is sharp, and use it through a duality that exchanges the roles of points and directions; see Section~\ref{sec:5}.

\subsection*{Main ideas of the proof of Theorem~\ref{thm:exceptional}}
The main new idea of this paper already appears in the argument for the almost-everywhere statement in Corollary~\ref{thm:main}, which we explain first. We then indicate how this argument extends to the exceptional-set estimate in Theorem~\ref{thm:exceptional}.

Let $l+1<\alpha<\dimH E$, let $\mu$ be a nonzero, compactly supported $\alpha$-Frostman measure on $\R^n$ with $\spt\mu\subset E$, and let $V\in G(n,l)$. To show that $\interior_V\Pi_V(E)\neq\varnothing$, it suffices to show that the pushforward $(\Pi_V)_\#\mu$ has a nonzero continuous density. In \cite[Section~4]{HLS}, we decomposed $\mu=P_{\le0}\mu+\sum_{j\ge1}\mu_j$ with $\mu_j=P_j\mu$, where $P_j$ is the Littlewood--Paley projection to frequencies $|\xi|\simeq2^j$. Following Bourgain \cite{MR1097257}, we used Kakeya maximal estimates in dimension $l+1$ to bound, on average over $V$, the sup norms of the projections of $\mu_j$ onto $V$ by the $L^{l+1}$ norms of the projections of $\mu_j$ onto $(l+1)$-dimensional subspaces containing $V$. We estimated these $L^{l+1}$ norms by interpolation between $L^2$ and $L^\infty$, and this interpolation caused the main loss.

To make this precise, for $U\in G(n,l+1)$ and $g\in L^1(\R^n)$, we write $g_{U^\perp}$ for the density of $(\Pi_U)_\#(g\,dx)$ with respect to $\HH^{l+1}\restr U$. In the proof of~\cite[Lemma~4.2]{HLS} with $p=l+1$, the interpolation
\begin{equation}\label{eq:old-interpolation}
 \norm{(\mu_j)_{U^\perp}}_{L^{l+1}}^{l+1}
 \le\norm{(\mu_j)_{U^\perp}}_{L^\infty}^{l-1}\norm{(\mu_j)_{U^\perp}}_{L^2}^2
 \lesssim 2^{j(n-\alpha)(l-1)}\norm{(\mu_j)_{U^\perp}}_{L^2}^2
\end{equation}
produces the extra factor $2^{j(n-\alpha)(l-1)}$. This is where the loss comes from: $\mu$ is in general a singular measure, not a bounded function, so the $L^\infty$ norms of its projected pieces can grow with $j$.

The main new idea compared with \cite{HLS} is to replace $\mu$ by a bounded function, so that this growth disappears. We obtain such a function by truncating a density. Since $\mu$ has no density in general, we first project it onto a generic $m$-dimensional subspace $W$ with $l+1\le m<\alpha$. By Lemma~\ref{lem:findingdensity}, the projection $(\Pi_W)_\#\mu$ has a density $f_W$ in the Sobolev space $H^a(W)$ for some $a>0$, and we replace $f_W$ by the truncated density $h_W=\min\{f_W,1\}$. The truncation is harmless for two reasons. First, it preserves Sobolev regularity, by Lemma~\ref{lem:truncation}. Second, since $h_W\le f_W$, the projection of $h_W$ onto $V$ is dominated by $(\Pi_V)_\#\mu$ for every $V$ in the Grassmannian $G(W,l)$ of $l$-dimensional subspaces of $W$. Unlike in \cite{HLS}, we only need $(\Pi_V)_\#\mu$ to dominate a nonzero continuous density, so it suffices to show that the projection of $h_W$ onto $V$ has such a density.

Since $h_W$ is bounded, the analogue of \eqref{eq:old-interpolation} causes no loss: for $U\in G(W,l+1)$, with $U^\perp$ now denoting the orthogonal complement of $U$ in $W$, we have
\[
 \norm{(P_j^W h_W)_{U^\perp}}_{L^{l+1}}^{l+1}
 \lesssim\norm{h_W}_{L^\infty}^{l-1}\norm{(P_j^W h_W)_{U^\perp}}_{L^2}^2
 \lesssim\norm{(P_j^W h_W)_{U^\perp}}_{L^2}^2,
\]
where $P_j^W$ denotes the Littlewood--Paley projection on $W$. Without this loss, Bourgain's argument and the sharp Kakeya maximal estimate \eqref{eq:kakeya} show that, on average over $V\in G(W,l)$, the sup norms of the Littlewood--Paley pieces of the projection of $h_W$ onto $V$ decay in $j$; this is where the assumption $\dimH E>l+1$ is used. Hence, these pieces can be summed, and the projection of $h_W$ onto $V$ has a nonzero continuous density for almost every $V\in G(W,l)$ (see Lemmas~\ref{lem:maximal-line} and~\ref{lem:continuity}). Averaging over $W\in G(n,m)$, we pass from the slices $G(W,l)$ to $G(n,l)$ and obtain the almost-everywhere statement in Corollary~\ref{thm:main}.

To extend the argument to the exceptional-set estimate in Theorem~\ref{thm:exceptional}, we replace the two averages above, over $V\in G(W,l)$ and over $W\in G(n,m)$, by dimension estimates. For the first, Lemma~\ref{lem:angular-frostman} transfers the averaged estimates to Frostman measures on $G(W,l)$; this bounds the dimension of the exceptional set within almost every slice $G(W,l)$ (see Proposition~\ref{prop:bounded-exceptional}). For the second, we prove a slicing theorem for Grassmannians, Theorem~\ref{thm:slicing}, which passes from these bounds on the slices to a bound on $G(n,l)$.

\subsection*{Organization}
The paper is organized as follows. In Section~\ref{sec:2}, we fix our notation and gather some preliminary results. In Section~\ref{sec:3}, we prove an analogue of the Marstrand--Mattila slicing theorem for Grassmannians. In Section~\ref{sec:4}, we use the Kakeya maximal estimate to show that the projections of bounded Sobolev functions have nonzero continuous densities outside a set of small dimension, and combine this with Theorem~\ref{thm:slicing} to prove Theorem~\ref{thm:exceptional}. Finally, in Section~\ref{sec:5}, we construct the sharpness examples and prove Theorem~\ref{thm:sharpness}.

\section{Preliminaries}\label{sec:2}

\subsection{Notation}\label{sec:notation}
We begin with the general notation used throughout the paper; more specific notation is introduced where it is first needed.

For nonnegative quantities $A$ and $B$, we write $A\lesssim B$ if $A\le CB$ for a constant $C$ independent of the variables in the estimate, and $A\simeq B$ if both $A\lesssim B$ and $B\lesssim A$. Implicit constants may depend on the dimensions and on other fixed parameters; a subscript, as in $A\lesssim_\varepsilon B$, indicates dependence on the specified parameter.

We write $\Leb^d$, or $dx$, for Lebesgue measure on $\R^d$ and $\HH^k$ for $k$-dimensional Hausdorff measure. For a measure $\mu$ and a set $A$, $\mu\restr A$ denotes the restriction of $\mu$ to $A$. We frequently use two operations on measures: multiplication by a density and pushforward. For a Borel function $f$ that is nonnegative or $\mu$-integrable, $f\mu$ denotes the (possibly signed) measure $A\mapsto\int_A f\,d\mu$, as in $g\,dx$ or $f\,\HH^k\restr V$. For a Borel map $T$, $T_\#\mu=\mu\circ T^{-1}$ denotes the pushforward of $\mu$. We write $\nu_1\le\nu_2$, and say that $\nu_2$ dominates $\nu_1$, if $\nu_1(A)\le\nu_2(A)$ for every Borel set $A$. Finally, $\spt\mu$ denotes the support of a measure $\mu$, and $\spt g=\spt(|g|\,dx)$ for $g\in L^1$.

We normalize the Fourier transforms of a function $f$ and of a finite measure $\mu$ on $\R^d$ by
\[
 \widehat f(\xi)=\int_{\R^d}f(x)e^{-2\pi i x\cdot\xi}\,dx
 \quad\text{and}\quad
 \widehat\mu(\xi)=\int_{\R^d}e^{-2\pi i x\cdot\xi}\,d\mu(x),
\]
where $\xi\in\R^d$ and $x\cdot\xi$ is the Euclidean inner product.

Frostman measures appear both on Euclidean spaces and on Grassmannians, so we define them on a general metric space $Y$: a finite Borel measure $\omega$ on $Y$ is called $t$-Frostman if there is a constant $C_\omega$ such that, for each ball $B(y,u)$ of radius $u$ centered at $y$,
\[
 \omega(B(y,u))\le C_\omega u^t,
\]
for all $y\in Y$ and $0<u\leq1$.

For a Euclidean space $Y$, let $G(Y,l)$ denote the Grassmannian of $l$-dimensional linear subspaces of $Y$, equipped with its orthogonally invariant probability measure $\gamma_{Y,l}$; thus, $G(n,l)=G(\R^n,l)$ and $\gamma_{n,l}=\gamma_{\R^n,l}$. For integers $0\le l\le k$, we write $D(k,l)=l(k-l)$ for the dimension of $G(k,l)$. We regard $G(n,l)$ as a metric space with the metric
\[
 (V,V')\mapsto\norm{\Pi_V-\Pi_{V'}}_{\mathrm{op}},
\]
and balls, Hausdorff dimensions and Frostman conditions on $G(n,l)$ refer to this metric.

Since we use matrices as graph coordinates on $G(n,l)$ (see Section~\ref{sec:graph}), we write $\R^{a\times b}$ for the space of real matrices with $a$ rows and $b$ columns, which we regard as linear maps from $\R^b$ to $\R^a$, and we identify $\R^{a\times b}$ with $\R^{ab}$ through matrix entries. Under this identification, the Euclidean inner product is
$\langle\mA,\mB\rangle=\sum_{i,j}\mA_{ij}\mB_{ij}=\operatorname{tr}(\mA^T\mB)$,
and the Euclidean norm $|\mA|$ is the Frobenius norm. In particular, $\langle x,y\rangle=x\cdot y$ for column vectors $x,y\in\R^{a\times1}=\R^a$. Moreover, $|\mA|^2$ is the sum of the squared norms of the columns of $\mA$, and applying the Cauchy--Schwarz inequality to each entry of $\mA\mB$ gives
$|\mA\mB|\le|\mA||\mB|$
whenever the product $\mA\mB$ is defined.

\subsection{Riesz energy and Sobolev regularity of projections}  

We first recall some standard facts about Riesz energies and Sobolev spaces; see \cite[Chapters~3 and 5, and Section 17.1]{MR3617376}. Let $\mu$ be a finite positive Borel measure on $\R^n$.
For a linear subspace $V$ of $\R^n$, we write
$\mu_V=(\Pi_V)_\#\mu$ for the orthogonal projection
of $\mu$ onto $V$.
For $0<t<n$, the $t$-energy of $\mu$ is defined by
\[
 I_t(\mu)
 =\iint |x-y|^{-t}\,d\mu(x)\,d\mu(y).
\]
The Riesz energy has the Fourier representation \cite[Theorem~3.10]{MR3617376}
\begin{align*}
 I_t(\mu)
 =c_{n,t}\int_{\R^n}
 |\widehat\mu(\xi)|^2|\xi|^{t-n}\,d\xi,
\end{align*}
for some constant $c_{n,t}>0$, where both sides may be infinite.

For $a>0$, let $H^a(\R^m)$ denote the Sobolev space, equipped with the norm
\[
 \norm f_{H^a}^2:=\int_{\R^m}(1+|\xi|^2)^a|\widehat f(\xi)|^2\,d\xi.
\]
For an $m$-dimensional subspace $W$, we define $H^a(W)$ by identifying $W$
with $\R^m$ through an orthonormal basis.

We use the following lemma in the first step of the proof of Theorem~\ref{thm:exceptional}, where we project a Frostman measure on a compact subset of $E$ onto a generic $m$-dimensional subspace. It essentially follows from \cite[Proposition~6.1]{MR1749437}, which is stated in terms of Sobolev dimension; see also \cite[Theorem~5.11]{MR3617376}. We include a short direct proof.

\begin{lemma}\label{lem:findingdensity}
Let $1\le m<n$, $0<a<1$, and $m+2a<n$. Suppose that $\mu$ is a compactly
supported probability measure on $\R^n$ with $I_{m+2a}(\mu)<\infty$.
For $\gamma_{n,m}$-almost every $W\in G(n,m)$, there is a nonnegative
function $f_W\in H^a(W)$ such that $\mu_W=f_W\,\HH^m\restr W$.
Moreover,
$\spt f_W\subset\Pi_W(\spt\mu)$ and $\int_Wf_W\,d\HH^m=1$.
\end{lemma}

\begin{proof}
We first record the following integration formula, obtained from polar coordinates and the orthogonal invariance of $\gamma_{n,m}$, as in the proof of \cite[(24.2)]{MR3617376}. For every nonnegative Borel function $F$ on $\R^n$,
\begin{equation}\label{eq:grassmann-polar}
 \int_{G(n,m)}\int_W F(\xi)\,d\HH^m(\xi)\,d\gamma_{n,m}(W)
 =c_{n,m}\int_{\R^n}F(\xi)|\xi|^{m-n}\,d\xi
\end{equation}
for some constant $c_{n,m}>0$.

We now apply \eqref{eq:grassmann-polar} to
\[
 F(\xi)=(1+|\xi|^2)^a|\widehat\mu(\xi)|^2.
\]
Since $\widehat{\mu_W}$ is the restriction of $\widehat\mu$ to $W$, the left-hand side becomes the left-hand side of \eqref{eq:projected-fourier} below. To bound the right-hand side, we split it into the regions $|\xi|\le1$, where $|\widehat\mu|\le1$ and $|\xi|^{m-n}$ is integrable, and $|\xi|>1$, where $(1+|\xi|^2)^a\lesssim_a|\xi|^{2a}$. The Fourier representation of $I_{m+2a}(\mu)$ then gives
\begin{equation}\label{eq:projected-fourier}
 \int_{G(n,m)}\int_W(1+|\xi|^2)^a|\widehat{\mu_W}(\xi)|^2\,d\HH^m(\xi)\,d\gamma_{n,m}(W)\lesssim_{n,m,a}1+I_{m+2a}(\mu)<\infty.
\end{equation}
In particular, for $\gamma_{n,m}$-almost every $W\in G(n,m)$, the inner integral in \eqref{eq:projected-fourier} is finite, so $\widehat{\mu_W}\in L^2(W)$ and, by Plancherel's theorem, there is a function $f_W\in L^2(W)$ whose Fourier transform is $\widehat{\mu_W}$. For such $W$, we have
\[
 \mu_W=f_W\,\HH^m\restr W,
\]
since both sides have the same Fourier transform; moreover, $f_W\in H^a(W)$ by \eqref{eq:projected-fourier}.

Finally, since $\mu_W$ is a probability measure supported in the compact set $\Pi_W(\spt\mu)$, its density $f_W$ is nonnegative, satisfies $\spt f_W\subset\Pi_W(\spt\mu)$, and has integral $1$.
\end{proof}

\subsection{Sliced measures and their energy}

We next recall sliced measures, which decompose a measure into pieces supported on the affine subspaces parallel to a fixed subspace; see \cite[Chapter~6]{MR3617376}.

\begin{definition}\label{def:sliced}
Let $\mu$ be a compactly supported finite positive measure on $\R^n$, and let $W\in G(n,m)$ with $\mu_W\ll(\HH^m\restr W)$. By \cite[Section~6.1]{MR3617376}, there are finite positive measures $\mu_{W,w}$, $w\in W$, determined uniquely for $\HH^m$-almost every $w$, such that $\mu_{W,w}$ is supported on $\spt(\mu)\cap(W^\perp+w)$ and, for every $\varphi\in C_c(\R^n)$, the function $w\mapsto\int\varphi\,d\mu_{W,w}$ is measurable and
\begin{equation}\label{eq:disintegration}
\int_W\int \varphi\,d\mu_{W,w}\,d\HH^m(w)
=\int_{\R^n}\varphi\,d\mu.
\end{equation}
We call $\mu_{W,w}$ \emph{the sliced measures} of $\mu$ on the planes $W^\perp+w$.
\end{definition}

Since every $\mu_{W,w}$ is supported in $\spt\mu$, multiplying $\varphi$ by a function in $C_c(\R^n)$ equal to $1$ on $\spt\mu$ shows that \eqref{eq:disintegration} holds for every continuous function $\varphi$ on $\R^n$; in particular,
\[
 \int_W\mu_{W,w}(\R^n)\,d\HH^m(w)=\mu(\R^n).
\]

We will use the following estimate \cite[Proposition~6.3]{MR3617376} to show that almost all sliced measures have finite energy.

\begin{lemma}\label{lem:sliced-energy}
Let $1\le m<n$ and $m<s<n$. Let $\mu$ be a compactly supported finite positive measure on $\R^n$, and let $W\in G(n,m)$ with $\mu_W\ll(\HH^m\restr W)$. Then the sliced measures $\mu_{W,w}$ of $\mu$ satisfy
\[
\int_W I_{s-m}(\mu_{W,w})\,d\HH^m(w)
\lesssim_{n,m,s}\int_{\R^n}|\Pi_{W^\perp}(\xi)|^{s-n}|\widehat\mu(\xi)|^2\,d\xi.
\]
\end{lemma}

\subsection{Graph coordinates on Grassmannians}\label{sec:graph}

Recall that $G(n,l)$ is a compact smooth manifold of dimension $D(n,l)$; see \cite[Chapter~5]{MR3617376}. Local charts allow us to treat subsets of $G(n,l)$ and measures on them as in Euclidean space. We use the following charts, which describe the subspaces near a fixed $V_0\in G(n,l)$ as graphs of linear maps from $V_0$ to $V_0^\perp$.

\begin{definition}\label{def:graph}
Let $1\le l<n$ and $V_0\in G(n,l)$. For a linear map $\mA\colon V_0\to V_0^\perp$, let
\[
    V_{\mA}=\{x+\mA x:x\in V_0\}
\]
be its graph. In orthonormal coordinates with $V_0=\R^l\times\{0\}^{n-l}$, we identify $\mA$ with a matrix in $\R^{(n-l)\times l}$, so that
\[
    V_{\mA}=\{(x,\mA x):x\in\R^l\}
    \quad\text{and}\quad
    V_{\mA}^\perp
    =\{(-\mA^Ty,y):y\in\R^{n-l}\}.
\]
We call $\mA$ \emph{the graph coordinates of $V_{\mA}$ over $V_0$}, and the map $\mA\mapsto V_{\mA}$ \emph{the graph chart over $V_0$}.
\end{definition}

The graph chart over $V_0$ is indeed a chart of $G(n,l)$: it is a diffeomorphism from $\R^{(n-l)\times l}$ onto the open set of all $V\in G(n,l)$ with $V\cap V_0^\perp=\{0\}$, that is, of all $V$ on which $\Pi_{V_0}$ is injective \cite[Example~1.36]{MR2954043}. Consequently, for every compact set $K\subset\R^{(n-l)\times l}$, the restriction of the graph chart to $K$ is bi-Lipschitz onto its image.
This allows us to compute Hausdorff dimensions and handle Frostman measures in graph coordinates: the restriction preserves the Hausdorff dimension of subsets of $K$, and the pushforward under $V_\mA\mapsto\mA$ of a $t$-Frostman measure on $G(n,l)$ supported in $\{V_\mA:\mA\in K\}$ is again $t$-Frostman.

To compare $\gamma_{n,l}$ with Lebesgue measure in graph coordinates, we relate it to the Haar probability measure on $O(n)$. Since this measure is invariant, its pushforward under the smooth map $g\mapsto g(V_0)$ from $O(n)$ onto $G(n,l)$ is an orthogonally invariant probability measure, and hence equals $\gamma_{n,l}$ \cite[Section~5.3]{MR3617376}. Consequently, $\gamma_{n,l}$ inherits a continuous positive density $\phi$ in these coordinates, that is,
\begin{equation}\label{eq:graph-density}
    \int_{\R^{(n-l)\times l}}
    F(V_{\mA})\,\phi(\mA)\,d\mA
    =
    \int_{\{V_{\mA}:\,\mA\in\R^{(n-l)\times l}\}}
    F\,d\gamma_{n,l},
\end{equation}
for every nonnegative Borel measurable function $F$;
in particular, $\phi$ is bounded above and below by positive
constants on bounded sets.

Since a single graph chart does not cover $G(n,l)$, we use finitely many of them when working with arbitrary subsets and measures in Sections~\ref{sec:3} and~\ref{sec:4}. The graph charts over the coordinate subspaces of dimension $l$ cover $G(n,l)$, because every $V\in G(n,l)$ satisfies $V\cap V_0^\perp=\{0\}$ for some such subspace $V_0$. By compactness of $G(n,l)$, there is $R_0=R_0(n,l)$ such that these charts still do so when restricted to the cube $[-R_0,R_0]^{(n-l)\times l}$. After permuting coordinates, we may therefore work in the chart over  $V_0=\R^l\times\{0\}^{n-l}$ with graph coordinates in this cube, where the bi-Lipschitz and density bounds of the previous two paragraphs hold uniformly.


\section{A slicing theorem for Grassmannians}\label{sec:3}
In this section, we prove a slicing theorem for subsets of $G(n,l)$. If $W$ is a linear subspace of $\R^n$ of dimension $m\ge l$, we regard $G(W,l)=\{V\in G(n,l):V\subset W\}$ as a subset of $G(n,l)$. For $V,V'\in G(W,l)$, the operator $\Pi_V-\Pi_{V'}$ vanishes on $W^\perp$ and maps $W$ into itself. Hence, the metric of $G(n,l)$ restricts to the metric of $G(W,l)$ defined in the same way, and every linear isometry from $W$ onto $\R^m$ induces an isometry from $G(W,l)$ onto $G(m,l)$.

Fix integers $1\le l<m<n$ and let $W\in G(n,m)$. We call the sets $G(W,l)$ \emph{the slices of $G(n,l)$}. Slices enter the proof of Theorem~\ref{thm:exceptional} as follows: there, $\mathcal Z$ is a Borel set containing the exceptional set $\Bad_l(E)$, and we bound $\dimH(\mathcal Z\cap G(W,l))$ for $\gamma_{n,m}$-almost every $W\in G(n,m)$. The following theorem then converts these bounds into a bound for $\dimH\mathcal Z$.

\begin{theorem}
\label{thm:slicing}
Let $1\le l<m<n$ and $0<\kappa<m-l$. Suppose that $\mathcal Z\subset G(n,l)$
is Borel and, for $\gamma_{n,m}$-almost every $W\in G(n,m)$,
\begin{equation}\label{eq:slicing-hypothesis}
 \dimH\bigl(\mathcal Z\cap G(W,l)\bigr)\le D(m,l)-\kappa.
\end{equation}
Then $\dimH\mathcal Z\le D(n,l)-\kappa$.
\end{theorem}

Theorem~\ref{thm:slicing} is an analogue of the Marstrand--Mattila slicing theorem \cite{MR0063439,MR0409774}; see also \cite[Theorem~6.8]{MR3617376}. This theorem concerns the intersections of a set in $\R^d$ with affine planes: if $1\le k\le d-1$ and $A\subset\R^d$ is a Borel set with $\dimH A>\sigma$ for some $k<\sigma<d$, then, for $\gamma_{d,k}$-almost every $V\in G(d,k)$,
\[
  \HH^k\bigl(\{a\in V:\dimH(A\cap(V^\perp+a))>\sigma-k\}\bigr)>0.
\]
Taking the contrapositive, we see that if, for $\gamma_{d,k}$-almost every $V\in G(d,k)$,
\[
  \dimH\bigl(A\cap(V^\perp+a)\bigr)\le\sigma-k
  \quad\text{for $\HH^k$-almost every } a\in V,
\]
then $\dimH A\le\sigma$. Here $\sigma-k$ is the generic dimension of such intersections: affine planes of codimension $k$ typically cut a set of dimension $\sigma>k$ in sets of dimension $\sigma-k$.

In the setting of Theorem~\ref{thm:slicing}, the role of $k$ is played by the codimension of the slices $G(W,l)$ in $G(n,l)$, which is $D(n,l)-D(m,l)=l(n-m)$. Hence the bound $\sigma-k$ becomes $\sigma-l(n-m)$, which equals $D(m,l)-\kappa$ when $\sigma=D(n,l)-\kappa$. Thus, as in the classical setting, Theorem~\ref{thm:slicing} passes from the bound $D(m,l)-\kappa$ for almost all intersections $\mathcal Z\cap G(W,l)$ to the bound $D(n,l)-\kappa$ for $\mathcal Z$. As for the range of $\kappa$, the classical condition $\sigma>k$ says that the generic dimension $\sigma-k$ is positive. In our setting, this means $\kappa<D(m,l)$. Since $D(m,l)=l(m-l)$, the condition $\kappa<m-l$ in Theorem~\ref{thm:slicing} is stronger when $l\ge2$, but agrees with $\kappa<D(m,l)$ when $l=1$.

With these identifications, we can now compare the two results directly: for $l=1$, Theorem~\ref{thm:slicing} is essentially the Marstrand--Mattila slicing theorem. Indeed, $G(n,1)$ is the projective space of lines through the origin, and the slices $G(W,1)$ are its $(m-1)$-dimensional projective subspaces. In the graph coordinates of Definition~\ref{def:graph}, a point $a\in\R^{n-1}$ corresponds to the line spanned by $(1,a)$. This line lies in $W$ if and only if $(1,a)\in W$, so $G(W,1)$ becomes the set $\{a\in\R^{n-1}:(1,a)\in W\}$. For almost every $W$, this set is an affine $(m-1)$-plane, and every affine $(m-1)$-plane in $\R^{n-1}$ arises in this way. Since this change of coordinates is smooth, the case $l=1$ follows from the theorem above, applied with $d=n-1$ and $k=n-m$. Theorem~\ref{thm:slicing} therefore extends the Marstrand--Mattila slicing theorem from the projective space $G(n,1)$ to the Grassmannians $G(n,l)$.

For $l\ge2$, however, the two results differ in an essential way. As in the case $l=1$, the graph coordinates identify an open dense subset of $G(n,l)$ with $\R^{D(n,l)}$, and almost every slice becomes an affine plane, now of dimension $D(m,l)$ (see \eqref{eq:slice-plane} below). But only a \emph{small} family of directions arises in this way. Indeed, the directions of these planes form a family of dimension $(m-l)(n-m)$, whereas the directions of all affine planes of dimension $D(m,l)$ in $\R^{D(n,l)}$ form a family of dimension $D(m,l)\,l(n-m)=l^2(m-l)(n-m)$, which is strictly larger since $l\ge2$. Thus, these directions form a subfamily of measure zero, so the classical theorem, which concerns almost every direction, does not apply to the slices.

To prove Theorem~\ref{thm:slicing}, we generalize the Fourier-analytic proof of the case $l=1$, which goes back to Orponen \cite{MR3145914}; see also \cite[Chapter~6]{MR3617376}. The main new ingredient is the following averaging estimate, which we will apply with $q=n-m$ and $r=m-l$. In graph coordinates, the slices become affine planes whose directions are parametrized by matrices $\mC\in\R^{q\times r}$, and $(\xi,\eta)\in\R^{r\times l}\times\R^{q\times l}$ will be the Fourier variable dual to the graph coordinates of $V\in G(n,l)$. The averaging over $\mC$ in the lemma plays the role of the averaging over all directions in the proof of \cite[Proposition~6.4]{MR3617376}, and the condition $\rho<r$ is the source of the restriction on $\kappa$ in Theorem~\ref{thm:slicing}.

\begin{lemma}\label{lem:averaging}
Let $l,q,r\ge1$ be integers, $0<\rho<r$, and $\Lambda\subset\R^{q\times r}$ a closed ball. Then
\begin{equation}\label{eq:averaging}
 \int_{\Lambda}|\xi+\mC^T\eta|^{-\rho}\,d\mC\lesssim|(\xi,\eta)|^{-\rho}
 \quad\text{for all nonzero }(\xi,\eta)\in\R^{r\times l}\times\R^{q\times l},
\end{equation}
where $d\mC$ denotes Lebesgue measure on $\R^{q\times r}$, $|(\xi,\eta)|=(|\xi|^2+|\eta|^2)^{1/2}$, and the implicit constant depends only on $l$, $q$, $r$, $\rho$ and $\Lambda$.
\end{lemma}

\begin{proof}
Both sides of \eqref{eq:averaging} are homogeneous of degree $-\rho$ in $(\xi,\eta)$, so we may assume that $|(\xi,\eta)|=1$; it then suffices to bound the left-hand side by a constant depending only on $l$, $q$, $r$, $\rho$ and $\Lambda$. Let $R\ge1$ be such that $\Lambda\subset\{|\mC|\le R\}$. We distinguish two cases according to the size of $\eta$.

If $|\eta|\le1/(4R)$, then $|\xi|\ge1/2$ since $|(\xi,\eta)|=1$, and $|\mC^T\eta|\le|\mC||\eta|\le1/4$ for $\mC\in\Lambda$ (see Section~\ref{sec:notation}). Hence, $$
 |\xi+\mC^T\eta|\ge|\xi|-|\mC^T\eta|\ge1/4,$$
so the integrand is at most $4^\rho$, and the integral is at most $4^\rho\Leb^{qr}(\Lambda)$.

Suppose now that $|\eta|>1/(4R)$. For $k=1,\ldots,l$, let $\xi_k\in\R^r$ and $\eta_k\in\R^q$ denote the $k$-th columns of $\xi$ and $\eta$, so that the $k$-th column of $\xi+\mC^T\eta$ is $\xi_k+\mC^T\eta_k$. Since the norm of a matrix is at least the norm of each of its columns, for each $k=1,\ldots,l$,
\begin{equation}\label{eq:column-bound}
 |\xi+\mC^T\eta|\ge|\xi_k+\mC^T\eta_k|.
\end{equation}
We will show that
\begin{equation}\label{eq:vector-averaging}
 \int_\Lambda|u+\mC^Tv|^{-\rho}\,d\mC\lesssim|v|^{-\rho},
\end{equation}
for all $u\in\R^r$ and nonzero $v\in\R^q$.
As $|\eta|^2=\sum_{k=1}^l|\eta_k|^2$, we can choose $k$ with
$|\eta_k|\ge|\eta|/\sqrt l>1/(4R\sqrt l)$.
Then \eqref{eq:column-bound} and \eqref{eq:vector-averaging} with $u=\xi_k$ and $v=\eta_k$ give
\[
 \int_\Lambda|\xi+\mC^T\eta|^{-\rho}\,d\mC
 \le\int_\Lambda|\xi_k+\mC^T\eta_k|^{-\rho}\,d\mC
 \lesssim|\eta_k|^{-\rho}
 <(4R\sqrt l)^\rho.
\]

It remains to prove \eqref{eq:vector-averaging}. Fix $u\in\R^r$ and a nonzero $v\in\R^q$. The integrand depends on $\mC$ only through $\mC^Tv\in\R^r$, so we reduce the integral over $\Lambda\subset\R^{q\times r}$ to an integral over $\R^r$. To this end, write the $i$-th column of $\mC$ as $y_iv/|v|+w_i$ for $i=1,\ldots,r$, where $y_i\in\R$ and $w_i\in v^\perp$, the orthogonal complement of $v$ in $\R^q$. With $y=(y_1,\ldots,y_r)\in\R^r$, we then have
\begin{equation}\label{eq:column-coordinates}
 \mC^Tv=|v|y
 \quad\text{and}\quad
 |\mC|^2=|y|^2+\sum_{i=1}^r|w_i|^2,
\end{equation}
where the first identity holds because the $i$-th entry of $\mC^Tv$ is the inner product of $v$ with the $i$-th column of $\mC$, and the second because $y_i^2+|w_i|^2$ is the squared norm of the $i$-th column of $\mC$. Thus, $\mC\mapsto(y,w_1,\ldots,w_r)$ is an orthogonal change of variables from $\R^{q\times r}$ onto $\R^r\times(v^\perp)^r$. By the first identity in \eqref{eq:column-coordinates}, the integrand equals $\bigl|u+|v|y\bigr|^{-\rho}$ and does not depend on $w_1,\ldots,w_r$; by the second, $|y|\le R$ and $|w_i|\le R$ for $\mC\in\Lambda$. Hence, by Tonelli's theorem, integrating out $w_1,\ldots,w_r$, which lie in balls of radius $R$ in $v^\perp$, contributes at most a factor depending on $q$, $r$ and $R$, and we obtain
\begin{align*}
 \int_\Lambda|u+\mC^Tv|^{-\rho}\,d\mC
 &\lesssim\int_{|y|\le R}\bigl|u+|v|y\bigr|^{-\rho}\,dy
 =|v|^{-\rho}\int_{|y|\le R}\bigl|y+u/|v|\bigr|^{-\rho}\,dy\\
 &\le|v|^{-\rho}\int_{|y|\le R}|y|^{-\rho}\,dy\lesssim|v|^{-\rho},
\end{align*}
where the second inequality holds because the integral of the radially decreasing function $|\cdot|^{-\rho}$ over a ball of radius $R$ is largest when the ball is centered at the origin, and the last because $\rho<r$.
\end{proof}

With Lemma~\ref{lem:averaging} in hand, we now turn to the proof of Theorem~\ref{thm:slicing}.

\begin{proof}[Proof of Theorem~\ref{thm:slicing}]
Suppose, for a contradiction, that $\dimH\mathcal Z>D(n,l)-\kappa$, and choose $0<\rho<\kappa$ such that $\dimH\mathcal Z>D(n,l)-\rho$.

\proofstep{1}{Passing to graph coordinates}
We first choose a Frostman measure in graph coordinates. By Section~\ref{sec:graph}, $G(n,l)$ is covered by finitely many images of $[-R_0,R_0]^{(n-l)\times l}$ under graph charts over coordinate subspaces. Since $\mathcal Z$ is Borel, one of these images contains a compact set $\mathcal F\subset\mathcal Z$ with $\dimH\mathcal F>D(n,l)-\rho$. Permuting coordinates preserves the hypothesis, so we may assume that the corresponding chart is the graph chart over $\R^l\times\{0\}^{n-l}$, whose graph coordinates are matrices in $\R^{(n-l)\times l}$. With $\R^n=\R^l\times\R^{m-l}\times\R^{n-m}$, we split such a matrix accordingly into its first $m-l$ rows and its last $n-m$ rows,
\[
 \begin{pmatrix}\mX\\ \mY\end{pmatrix}\in\R^{(n-l)\times l},
 \quad \mX\in\R^{(m-l)\times l}\quad\text{and}\quad \mY\in\R^{(n-m)\times l},
\]
which identifies $\R^{(n-l)\times l}$ with $\R^{(m-l)\times l}\times\R^{(n-m)\times l}=\R^{D(n,l)}$. We write $V_{\mX,\mY}$ for the subspace with these graph coordinates, that is,
\[
 V_{\mX,\mY}=\{(x,\mX x,\mY x):x\in\R^l\}.
\]
The chart is bi-Lipschitz on compact sets, so the compact set $\{(\mX,\mY):V_{\mX,\mY}\in\mathcal F\}$ has Hausdorff dimension greater than $D(n,l)-\rho$. By Frostman's lemma, it supports a nonzero finite Borel measure $\nu$ with $I_{D(n,l)-\rho}(\nu)<\infty$.

Next, we describe the slices in these coordinates. We use the graph chart of $G(n,m)$ over $\R^l\times\R^{m-l}\times\{0\}^{n-m}$, whose graph coordinates are matrices in $\R^{(n-m)\times m}$. We split such a matrix accordingly into its first $l$ columns and its last $m-l$ columns,
\[
 \begin{pmatrix}\mB&\mC\end{pmatrix}\in\R^{(n-m)\times m},
 \quad \mB\in\R^{(n-m)\times l}\quad\text{and}\quad \mC\in\R^{(n-m)\times(m-l)},
\]
and write $W_{\mC,\mB}$ for the subspace with these graph coordinates, that is,
\[
 W_{\mC,\mB}=\{(x,z,\mB x+\mC z):x\in\R^l,\ z\in\R^{m-l}\}.
\]
Since, for each $x\in\R^l$, the point $(x,\mX x,\mY x)$ lies in $W_{\mC,\mB}$ if and only if $\mY x=\mB x+\mC(\mX x)$, we have
\begin{equation}\label{eq:slice-plane}
 V_{\mX,\mY}\subset W_{\mC,\mB}
 \quad\text{if and only if}\quad
 \mY=\mB+\mC\mX.
\end{equation}
Thus, the subspaces $V_{\mX,\mY}$ in the slice $G(W_{\mC,\mB},l)$ are those with $(\mX,\mY)$ in the affine plane $\{(\mX,\mY):\mY=\mB+\mC\mX\}$. For fixed $\mC$, these planes are parallel, and the linear map
\[
 T^\mC(\mX,\mY)=(\mX,\mY-\mC\mX)
\]
maps the plane $\{(\mX,\mY):\mY=\mB+\mC\mX\}$ onto $\R^{(m-l)\times l}\times\{\mB\}$ for every $\mB\in\R^{(n-m)\times l}$.

\proofstep{2}{Reducing to an energy estimate}
For each $\mC$, let
\[
 \nu^\mC=(T^\mC)_\#\nu,
\]
a compactly supported finite positive measure on $\R^{D(n,l)}$. We slice $\nu^\mC$ along the planes $\R^{(m-l)\times l}\times\{\mB\}$ by applying Definition~\ref{def:sliced} in $\R^{D(n,l)}$ with $U$ in place of $W$, where
\[
 U=\{0\}^{(m-l)\times l}\times\R^{(n-m)\times l}\quad\text{and}\quad
 U^\perp+(0,\mB)=\R^{(m-l)\times l}\times\{\mB\},
\]
and we identify $U$ with $\R^{(n-m)\times l}$ through $(0,\mB)\mapsto\mB$. If the projection $(\nu^\mC)_U=(\Pi_U)_\#\nu^\mC$ is absolutely continuous, that is, $(\nu^\mC)_U\ll\HH^{l(n-m)}\restr U$, then the definition gives the sliced measures
\[
 \nu_{\mC,\mB}:=(\nu^\mC)_{U,\mB}
\]
of $\nu^\mC$ on these planes, determined uniquely for almost every $\mB$, which we regard as measures on $\R^{(m-l)\times l}$. We will show that, for almost every $\mC$,
\begin{equation}\label{eq:sliced-energy-C}
 (\nu^\mC)_U\ll\HH^{l(n-m)}\restr U
 \quad\text{and}\quad
 \int_{\R^{(n-m)\times l}}I_{D(m,l)-\rho}(\nu_{\mC,\mB})\,d\mB<\infty.
\end{equation}

Assuming \eqref{eq:sliced-energy-C} for almost every $\mC$, we reach a contradiction as follows. By \eqref{eq:graph-density}, applied to $G(n,m)$, the measure $\gamma_{n,m}$ has a continuous positive density in the coordinates $(\mC,\mB)$ of the graph chart $(\mC,\mB)\mapsto W_{\mC,\mB}$, so the pairs $(\mC,\mB)$ for which $W_{\mC,\mB}$ lies in a $\gamma_{n,m}$-null set form a set of Lebesgue measure zero. Since \eqref{eq:slicing-hypothesis} holds for $\gamma_{n,m}$-almost every $W$, it holds for $W=W_{\mC,\mB}$ for almost every $(\mC,\mB)$, and by Fubini's theorem, for almost every $\mC$, it holds for $W=W_{\mC,\mB}$ for almost every $\mB$. We may therefore choose $\mC_0$ for which \eqref{eq:sliced-energy-C} holds with $\mC=\mC_0$ and
\begin{equation}\label{eq:slicing-good-planes}
 \dimH\bigl(\mathcal Z\cap G(W_{\mC_0,\mB},l)\bigr)\le D(m,l)-\kappa
 \quad\text{for almost every }\mB.
\end{equation}
By the first part of \eqref{eq:sliced-energy-C}, the sliced measures $\nu_{\mC_0,\mB}$ are defined, and taking $\varphi=1$ in \eqref{eq:disintegration}, we get
\[
 \int_{\R^{(n-m)\times l}}\nu_{\mC_0,\mB}(\R^{(m-l)\times l})\,d\mB=\nu^{\mC_0}(\R^{D(n,l)})=\nu(\R^{D(n,l)})>0,
\]
so $\nu_{\mC_0,\mB}\neq0$ for a set of $\mB$ of positive measure. By the second part of \eqref{eq:sliced-energy-C} and \eqref{eq:slicing-good-planes}, we can choose such a $\mB$ for which, in addition, $I_{D(m,l)-\rho}(\nu_{\mC_0,\mB})<\infty$ and the inequality in \eqref{eq:slicing-good-planes} holds. By Definition~\ref{def:sliced}, $\nu_{\mC_0,\mB}$ is supported in $\spt\nu^{\mC_0}=T^{\mC_0}(\spt\nu)$, so, as a measure on $\R^{(m-l)\times l}$, it is supported in the compact set
\[
 \{\mX:(\mX,\mB+\mC_0\mX)\in\spt\nu\}\subset\{\mX:V_{\mX,\mB+\mC_0\mX}\in\mathcal F\},
\]
and, by \eqref{eq:slice-plane}, every subspace $V_{\mX,\mB+\mC_0\mX}$ lies in $W_{\mC_0,\mB}$. A compact set supporting a nonzero measure with finite $(D(m,l)-\rho)$-energy has Hausdorff dimension at least $D(m,l)-\rho$, and the map $\mX\mapsto V_{\mX,\mB+\mC_0\mX}$ is bi-Lipschitz on compact sets. Consequently,
\[
 \dimH\bigl(\mathcal Z\cap G(W_{\mC_0,\mB},l)\bigr)\ge D(m,l)-\rho>D(m,l)-\kappa,
\]
which contradicts the choice of $\mB$. It remains to prove \eqref{eq:sliced-energy-C}.

\proofstep{3}{Proof of the energy estimate}
Both parts of \eqref{eq:sliced-energy-C} hold whenever
\[
 J(\mC)=\int_{\R^{D(n,l)}}|\xi|^{-\rho}\,|\widehat{\nu^\mC}(\xi,\eta)|^2\,d(\xi,\eta)<\infty.
\]
Indeed, let $\mC$ satisfy $J(\mC)<\infty$, and write points of $\R^{D(n,l)}=\R^{(m-l)\times l}\times\R^{(n-m)\times l}$ as $(\mX,\mB)$.
\begin{enumerate}
\item \emph{The first part of \eqref{eq:sliced-energy-C}.} Let $\pi_1(\mX,\mB)=\mX$ and $\pi_2(\mX,\mB)=\mB$ be the coordinate projections onto the two factors, and let $\lambda^\mC=(\pi_2)_\#\nu^\mC$. Since $\Pi_U(\mX,\mB)=(0,\mB)$, the measure $\lambda^\mC$ corresponds to $(\nu^\mC)_U$ under our identification of $U$ with $\R^{(n-m)\times l}$, so it suffices to show that $\lambda^\mC$ is absolutely continuous. Choose $\chi\in C_c^\infty(\R^{(m-l)\times l})$ with $\chi=1$ on the compact set $\pi_1(\spt\nu^\mC)$. Then, by Fourier inversion and Fubini's theorem,
\begin{align*}
 \widehat{\lambda^\mC}(\eta)
 &=\int\chi(\mX)\,e^{-2\pi i\langle\mB,\eta\rangle}\,d\nu^\mC(\mX,\mB)\\
 &=\int\Bigl(\int_{\R^{(m-l)\times l}}\widehat\chi(\xi)\,e^{2\pi i\langle\mX,\xi\rangle}\,d\xi\Bigr)e^{-2\pi i\langle\mB,\eta\rangle}\,d\nu^\mC(\mX,\mB)\\
 &=\int_{\R^{(m-l)\times l}}\widehat\chi(-\xi)\,\widehat{\nu^\mC}(\xi,\eta)\,d\xi.
\end{align*}
By the Cauchy--Schwarz inequality, for every $\eta\in\R^{(n-m)\times l}$,
\[
 |\widehat{\lambda^\mC}(\eta)|^2
 \le\Bigl(\int_{\R^{(m-l)\times l}}|\widehat\chi(\xi)|^2|\xi|^\rho\,d\xi\Bigr)
 \int_{\R^{(m-l)\times l}}|\xi|^{-\rho}\,|\widehat{\nu^\mC}(\xi,\eta)|^2\,d\xi,
\]
where the first factor is finite since $\widehat\chi$ is a Schwartz function. Integrating in $\eta$ and using $J(\mC)<\infty$, we see that $\widehat{\lambda^\mC}\in L^2(\R^{(n-m)\times l})$, so $\lambda^\mC$ has a density in $L^2(\R^{(n-m)\times l})$ by Plancherel's theorem. Thus, $(\nu^\mC)_U\ll\HH^{l(n-m)}\restr U$.
\item \emph{The second part of \eqref{eq:sliced-energy-C}.} Given the first part, we can apply Lemma~\ref{lem:sliced-energy} in $\R^{D(n,l)}$ with $U$ in place of $W$ and $s=D(n,l)-\rho$, which satisfies $\dim U<s<D(n,l)$ because
\[
 \dim U=l(n-m)=D(n,l)-D(m,l)\quad\text{and}\quad0<\rho<m-l\le D(m,l).
\]
As $s-\dim U=D(m,l)-\rho$ and $|\Pi_{U^\perp}(\xi,\eta)|=|\xi|$, the lemma gives
\[
 \int_{\R^{(n-m)\times l}}I_{D(m,l)-\rho}(\nu_{\mC,\mB})\,d\mB\lesssim J(\mC)<\infty.
\]
\end{enumerate}

It therefore suffices to show that $J(\mC)<\infty$ for almost every $\mC$, which follows by averaging over $\mC$. By the definition of $\nu^\mC$ and the identity $\langle\mC\mX,\eta\rangle=\langle\mX,\mC^T\eta\rangle$,
\begin{equation}\label{eq:fourier-nuC}
 \widehat{\nu^\mC}(\xi,\eta)=\widehat\nu(\xi-\mC^T\eta,\eta).
\end{equation}
Fix a closed ball $\Lambda\subset\R^{(n-m)\times(m-l)}$. As $\rho<\kappa<m-l$, Lemma~\ref{lem:averaging} applies with $q=n-m$ and $r=m-l$; together with Tonelli's theorem, \eqref{eq:fourier-nuC} and the change of variables $\xi\mapsto\xi+\mC^T\eta$, it gives
\begin{align*}
 \int_\Lambda J(\mC)\,d\mC
 &=\int_{\R^{D(n,l)}}\Bigl[\int_\Lambda|\xi+\mC^T\eta|^{-\rho}\,d\mC\Bigr]|\widehat\nu(\xi,\eta)|^2\,d(\xi,\eta)\\
 &\lesssim\int_{\R^{D(n,l)}}|(\xi,\eta)|^{-\rho}|\widehat\nu(\xi,\eta)|^2\,d(\xi,\eta)
 \simeq I_{D(n,l)-\rho}(\nu)<\infty.
\end{align*}
Hence, $J(\mC)<\infty$ for almost every $\mC\in\Lambda$. Taking $\Lambda=\{\mC:|\mC|\le k\}$ for $k=1,2,\ldots$, whose union is $\R^{(n-m)\times(m-l)}$, we conclude that $J(\mC)<\infty$ for almost every $\mC$. This completes the proof.
\end{proof}


\section{The exceptional-set estimate}\label{sec:4}
In this section, we prove Theorem~\ref{thm:exceptional}. Here, $n\ge3$, $1\le l\le n-2$, the estimate \eqref{eq:kakeya} holds in dimension $l+1$, and $E\subset\R^n$ is a Borel set with $\dimH E=s>l+1$. By the definition of $\Bad_l(E)$, the theorem asserts that $\Pi_V(E)$ has nonempty interior for all $V\in G(n,l)$ outside a set of Hausdorff dimension at most $l(n-l)+l+1-s$. A standard way to show this for a given $V$ is to find a measure on $E$ whose projection onto $V$ has a continuous density; see \cite{MR1749437} and \cite[Chapter~5]{MR3617376}. In contrast, we only require the projection to dominate a nonzero continuous density; this weaker requirement is the main difference in our argument. Accordingly, for a compactly supported finite positive measure $\mu$ on a Euclidean space $Y$, let $\mathcal A_\mu$ be the set of $V\in G(Y,l)$ for which the projection $\mu_V$ dominates such a density:
\begin{equation}\label{eq:A-mu}
 \mathcal A_\mu
 :=\left\{V\in G(Y,l):\exists\,0\not\equiv F\in C_c(V),\ F\ge0,
 \ F\,\HH^l\restr V\le\mu_V\right\}.
\end{equation}
For $V\in\mathcal A_\mu$, the set $\Pi_V(\spt\mu)$ has nonempty interior, since it contains $\spt\mu_V$ and hence the nonempty open set $\{F>0\}$, where $F$ is as in \eqref{eq:A-mu}. It is easily checked that $\mathcal A_\mu$ is a Borel set. If $\mu$ has a density $h$ with respect to Lebesgue measure, we write $\mathcal A_h$ for $\mathcal A_\mu$.

Let $\mu$ be a probability measure on a compact subset of $E$ with $I_\tau(\mu)<\infty$ for some noninteger $\tau$ with $l+1<\tau<s$. Since $\Bad_l(E)\subset G(n,l)\setminus\mathcal A_\mu$ by the observation after \eqref{eq:A-mu}, it suffices to bound the dimension of $G(n,l)\setminus\mathcal A_\mu$, which we do in the following three steps.
\begin{enumerate}
\item  We project $\mu$ onto an $m$-dimensional subspace $W$, where $m$ is the integer part of $\tau$; by Lemma~\ref{lem:findingdensity}, the projection $\mu_W$ has a density $f_W$ in a Sobolev space. We then replace $f_W$ by the truncated density $h_W=\min\{f_W,1\}$.
\item 
 For each such $W$, we bound the dimension of $G(W,l)\setminus\mathcal A_\mu$. If $V\subset W$, then $\mu_V$ is the projection of $\mu_W$ onto $V$, so the projection of $h_W$ onto $V$ is dominated by $\mu_V$. Hence, it is enough to show that this projection has a nonzero continuous density for all $V$ outside a set of small dimension.
\item  We pass from the slices $G(W,l)$ to $G(n,l)$. Theorem~\ref{thm:slicing} turns the bounds of the second step into a bound for the dimension of $G(n,l)\setminus\mathcal A_\mu$.
\end{enumerate}

We remark that the first step is the source of the improvement over our previous paper \cite{HLS}. The second step is based on Bourgain's argument for maximal $k$-plane transforms \cite{MR1097257}, which applies to bounded functions; see \cite[Section~24.3]{MR3617376}. In \cite[Section~4]{HLS}, we applied an argument of this type to a Frostman measure on $\R^n$, whose Littlewood--Paley pieces have $L^\infty$ norms that grow with the frequency. The boundedness of $h_W$ is what allows us to avoid the loss caused by this growth. 

The first step relies on the following lemma, which shows that the truncation $f\mapsto\min\{f,1\}$ preserves Sobolev regularity.

\begin{lemma}\label{lem:truncation}
Let $0<a<1$, and let $f\ge0$ belong to $H^a(\R^m)$. Then $h:=\min\{f,1\}$ satisfies
\[
 \norm{h}_{H^a}\lesssim_{m,a}\norm{f}_{H^a}.
\]
\end{lemma}

\begin{proof}
For $g\in L^2(\R^m)$, consider the homogeneous Sobolev norm of $g$ given by
\[
 [g]_{\dot H^a}^2:=\iint\frac{|g(x)-g(y)|^2}{|x-y|^{m+2a}}\,dx\,dy.
\]
Since $0<a<1$, Plancherel's theorem gives, for some $c_{m,a}>0$,
\[
 [g]_{\dot H^a}^2=c_{m,a}\int_{\R^m}|\xi|^{2a}|\widehat g(\xi)|^2\,d\xi,
\]
and hence
\[
 \norm{g}_{H^a}^2\simeq_{m,a}\norm{g}_{L^2}^2+[g]_{\dot H^a}^2.
\]
Since $0\le h\le f$ and $t\mapsto\min\{t,1\}$ is $1$-Lipschitz, we have
\[
 \norm h_{L^2}\le\norm f_{L^2}\quad\text{and}\quad|h(x)-h(y)|\le|f(x)-f(y)|.
\]
Hence, $[h]_{\dot H^a}\le[f]_{\dot H^a}$, and the lemma follows.
\end{proof}

Regarding the second step, we apply Bourgain's argument as adapted in \cite[Section~4]{HLS}; this is the only place where the Kakeya maximal estimate enters.
While in \cite{HLS} we only showed that projections have continuous densities for almost every $V$, here we extend the argument to bound the dimension of the exceptional set: the new ingredient is Lemma~\ref{lem:angular-frostman}, which transfers the averaged estimates to Frostman measures on $G(m,l)$. In this step, we prove the following proposition, in which $\R^m$ and $h$ play the roles of $W$ and $h_W$.

\begin{proposition}\label{prop:bounded-exceptional}
Let $1\le l<m$ and $0<a<1/2$, and assume that \eqref{eq:kakeya}
holds in dimension $l+1$.
Suppose that $h\ge0$ is a nonzero, compactly
supported function such that $h\in H^a(\R^m)\cap L^\infty(\R^m)$.
Then
\begin{align*}
 \dimH\bigl(G(m,l)\setminus\mathcal A_h\bigr)
 \le D(m,l)-(m-l-1+2a).
\end{align*}
\end{proposition}

Before giving the proof of Proposition \ref{prop:bounded-exceptional}, we turn to the proof of Theorem~\ref{thm:exceptional}, which combines Lemma~\ref{lem:truncation}, Proposition~\ref{prop:bounded-exceptional} and Theorem~\ref{thm:slicing}.

\begin{proof}[Proof of Theorem~\ref{thm:exceptional} assuming Proposition~\ref{prop:bounded-exceptional}]
Let $E\subset\R^n$ be a Borel set with $\dimH E=s>l+1$, and let
\[
 m=\lceil s\rceil-1,\quad\text{so that}\quad l+1\le m<s\le m+1.
\]
Fix $\tau$ with $m<\tau<s$. By Frostman's lemma, there is a compactly supported probability measure $\mu$ on $\R^n$ with $\spt\mu\subset E$ and $I_{\tau}(\mu)<\infty$.

Since $\Pi_V(\spt\mu)\subset\Pi_V(E)$ for every $V\in G(n,l)$, the observation after \eqref{eq:A-mu} shows that $\interior_V\Pi_V(E)\neq\varnothing$ for every $V\in\mathcal A_\mu$; that is,
\begin{equation}\label{eq:exceptional-in-Z}
 \Bad_l(E)\subset\mathcal Z:=G(n,l)\setminus\mathcal A_\mu .
\end{equation}
It therefore suffices to bound the dimension of $\mathcal Z$, which we do in the three steps described at the beginning of this section.

In the first step, we project $\mu$ onto $m$-dimensional subspaces and truncate the resulting densities. With $a=(\tau-m)/2$, we have $0<a<1/2$ and $m+2a=\tau<n$, so Lemma~\ref{lem:findingdensity} applies: for $\gamma_{n,m}$-almost every $W\in G(n,m)$, there is a nonnegative function $f_W\in H^a(W)$ such that $\mu_W=f_W\,\HH^m\restr W$. For such $W$, let
\[
 h_W=\min\{f_W,1\}
\]
be the truncated density. Then $0\le h_W\le f_W$, and $h_W$ is a nonzero, compactly supported function in $H^a(W)\cap L^\infty(W)$: it is bounded by $1$, supported in the compact set $\Pi_W(\spt\mu)$ as $f_W$ is, nonzero because $\int_W f_W\,d\HH^m=1$, and belongs to $H^a(W)$ by Lemma~\ref{lem:truncation}.

In the second step, we fix such a $W$ and bound the dimension of $\mathcal Z\cap G(W,l)=G(W,l)\setminus\mathcal A_\mu$. Let $V\in G(W,l)$. Since $V\subset W$, we have $\Pi_V\circ\Pi_W=\Pi_V$, and therefore
\[
 (\Pi_V)_\#(h_W\,\HH^m\restr W)\le(\Pi_V)_\#(f_W\,\HH^m\restr W)=(\Pi_V)_\#\mu_W=\mu_V.
\]
Consequently, if $V\in\mathcal A_{h_W}$, then $V\in\mathcal A_\mu$. In other words,
\[
 \mathcal Z\cap G(W,l)\subset G(W,l)\setminus\mathcal A_{h_W}.
\]
Identifying $W$ with $\R^m$ through an orthonormal basis and applying Proposition~\ref{prop:bounded-exceptional} to $h_W$, we obtain
\begin{align*}
\dimH\bigl(\mathcal Z\cap G(W,l)\bigr)&\le\dimH\bigl(G(W,l)\setminus\mathcal A_{h_W}\bigr)\\
 &\le D(m,l)-(m-l-1+2a)=D(m,l)-(\tau-l-1),
\end{align*}
for $\gamma_{n,m}$-almost every $W\in G(n,m)$.

In the final step, we pass from the slices $G(W,l)$ to $G(n,l)$. The set $\mathcal Z$ is Borel because $\mathcal A_\mu$ is, and $0<\tau-l-1<m-l$; hence we may apply Theorem~\ref{thm:slicing} to $\mathcal Z$ with $\kappa=\tau-l-1$. Its conclusion and \eqref{eq:exceptional-in-Z} give
\[
 \dimH\Bad_l(E)\le\dimH\mathcal Z\le D(n,l)-(\tau-l-1).
\]
Letting $\tau\nearrow s$ yields
\[
 \dimH\Bad_l(E)\le l(n-l)+l+1-s,
\]
and the proof is complete.
\end{proof}

The rest of this section is devoted to the proof of Proposition~\ref{prop:bounded-exceptional}. 

\subsection{Littlewood--Paley decomposition}\label{sec:LP}
We first recall the Littlewood--Paley decomposition in $\R^d$. Let $\vartheta\in C_c^\infty(\R^d)$ be a real-valued radial function such that $\vartheta\equiv1$ on $B(0,1)$ and $\vartheta=0$ outside $B(0,2)$. Implicit constants below may also depend on $\vartheta$. For $h\in L^1(\R^d)$, define the Littlewood--Paley projections
\begin{align*}
 \widehat{P_{\le0}h}(\xi)=\vartheta(\xi)\widehat h(\xi)\quad\text{and}\quad
 \widehat{P_jh}(\xi)=
 [\vartheta(2^{-j}\xi)-\vartheta(2^{-j+1}\xi)]\widehat h(\xi)
 \quad\text{for all}\,\, j\ge1.
\end{align*}
That is, $P_{\le0}$ and $P_j$ are the multiplier operators with multipliers $\vartheta$ and $\vartheta(2^{-j}\cdot)-\vartheta(2^{-j+1}\cdot)$, respectively; when these operators act on functions on a Euclidean subspace $U$, we write $P_j^U$. The multiplier of $P_j$ is supported in the annulus $\{2^{j-1}\le|\xi|\le2^{j+1}\}$, so $P_j$ localizes $h$ to frequencies $|\xi|\simeq2^j$. The same formulas, with $\widehat\mu$ in place of $\widehat h$, define $P_{\le0}\mu$ and $P_j\mu$ for a finite Borel measure $\mu$ on $\R^d$.

In physical space, $P_{\le0}$ and $P_j$ are convolution operators with Schwartz kernels. Denote the inverse Fourier transforms of $\vartheta$ and $\vartheta(\cdot)-\vartheta(2\cdot)$ by $\check\vartheta$ and $\eta$, respectively, and let $\eta_\delta(x)=\delta^{-d}\eta(x/\delta)$ for $\delta>0$. Then
\[
 P_{\le0}h=\check\vartheta*h\quad\text{and}\quad P_jh=\eta_{2^{-j}}*h\quad\text{for all}\,\, j\ge1.
\]

For $j\ge1$, let $h_j=P_jh$; these functions, together with $P_{\le0}h$, add up to $h$:
\begin{equation}\label{eq:LP-identity}
 h=P_{\le0}h+\sum_{j\ge1}h_j\quad\text{in }L^1(\R^d).
\end{equation}
For $J\ge0$, let
\[
 P_{\le J}=P_{\le0}+\sum_{j=1}^{J}P_j,
\]
so that its multiplier is $\vartheta(2^{-J}\cdot)$.

Although the functions $h_j$ in \eqref{eq:LP-identity} need not be compactly supported, they are negligible away from the support of $h$, since the kernel of $P_j$ is a Schwartz function at scale $2^{-j}$. The following standard lemma makes this precise, and we include a short proof for completeness.

\begin{lemma}\label{lem:tail}
Let $h\in L^1(\R^d)$ be supported in $B(0,1)$. For every $N>0$ and $j\ge1$,
\[
 |h_j(x)|\lesssim_{d,N}2^{-jN}(1+|x|)^{-d-2}\norm h_{L^1}\quad\text{for all} \,\,|x|\ge2.
\]
\end{lemma}

\begin{proof}
Let $\delta=2^{-j}$, so that $h_j=\eta_\delta*h$. Since $\eta$ is a Schwartz function, for every $L>0$,
\[
 |\eta_\delta(z)|=\delta^{-d}|\eta(z/\delta)|\lesssim_L\delta^{-d}|z/\delta|^{-L}=\delta^{L-d}|z|^{-L}\quad\text{for all nonzero }z\in\R^d.
\]
Now fix $x$ with $|x|\ge2$. For $y\in\spt h$, we have $|y|\le1\le|x|/2$, and hence $|x-y|\ge|x|/2$. Therefore,
\[
 |h_j(x)|\le\int|\eta_\delta(x-y)||h(y)|\,dy\lesssim_L\delta^{L-d}|x|^{-L}\norm h_{L^1}.
\]
Taking $L=\max\{N+d,d+2\}$, we have $\delta^{L-d}\le\delta^N=2^{-jN}$ since $\delta\le1$, and
\[
 |x|^{-L}\le|x|^{-d-2}\le(3/2)^{d+2}(1+|x|)^{-d-2}
\]
since $|x|\ge2$. This proves the claim.
\end{proof}

\subsection{The X-ray transform and the Kakeya maximal estimate}\label{sec:xray}
Next, we recall the X-ray transform and its maximal version, which connect projections with the Kakeya maximal function. If $V$ is an $l$-dimensional subspace of an $(l+1)$-dimensional subspace $U$, then the density of the projection of a function onto $V$ is obtained from the density of its projection onto $U$ by integrating along the lines in $U$ orthogonal to $V$. We make this precise in Section~\ref{sec:plane} and use it in Section~\ref{sec:proof-bounded-main}. 

Accordingly, we work in $\R^d$ and later take $d=l+1$. For a Schwartz function $g$ on $\R^d$ and $e\in\Sph^{d-1}$, define the X-ray transform $X_eg$ of $g$ by
\[
 X_eg(z):=\int_\R g(z+te)\,dt \quad\text{where}\,\, z\in e^\perp,
\]
and the maximal X-ray transform $\X g$ of $g$ by
\[
 \X g(e):=\sup_{z\in e^\perp}|X_eg(z)|.
\]

The Kakeya maximal estimate \eqref{eq:kakeya} enters our argument only through the next lemma, which shows that, up to a factor $2^{\varepsilon j}$ and a rapidly decaying error, the maximal X-ray transform of $h_j$ is controlled in $L^d$ by $h_j$ itself. The proof follows an argument of Bourgain \cite{MR1097257}, which controls averages along unit line segments by the Kakeya maximal function. The X-ray transform, however, integrates along entire lines, and we adapt his argument to this case.

\begin{lemma}\label{lem:maximal-line}
Assume that \eqref{eq:kakeya} holds in dimension $d$. Let $h\in L^1(\R^d)$ be supported in $B(0,1)$, and let $h_j=P_jh$, with $P_j$ as in Section~\ref{sec:LP}. Then, for every $\varepsilon>0$ and $N>0$,
\begin{align*}
 \norm{\X h_j}_{L^d(\Sph^{d-1})}
 \le C_{d,\varepsilon}2^{\varepsilon j}\norm{h_j}_{L^d(\R^d)}
      +C_{d,N}2^{-Nj}\norm h_{L^1}
 \quad\text{for all}\,\, j\ge1.
\end{align*}
\end{lemma}

\begin{proof}
Let $\delta=2^{-j}$, and fix $e\in\Sph^{d-1}$ and $z\in e^\perp$. We first show that every $g\in L^1(\R^d)$ with $\widehat g$ supported in $\{|\xi|\le2^{j+1}\}$ satisfies
\begin{equation}\label{eq:bourgain-local}
 \int_a^{a+1}|g(z+te)|\,dt\lesssim_d\Kak_\delta g(e)\qquad\text{for every }a\in\R,
\end{equation}
following the presentation in \cite[Lemma~24.5 and the proof of (24.7)]{MR3617376}. Such a function $g$ is essentially constant at scale $\delta$, so its integral along a unit line segment parallel to $e$ should be controlled by its averages over tubes of radius $\delta$ around the segment, that is, by $\Kak_\delta g(e)$. To make this precise, note that the multiplier $\vartheta(2^{-j-1}\cdot)$ of $P_{\le j+1}$ equals $1$ on the support of $\widehat g$, so $g=P_{\le j+1}g$. Since the kernel $2^{(j+1)d}\check\vartheta(2^{j+1}\cdot)$ of $P_{\le j+1}$ is a Schwartz function at scale $2^{-j-1}$, we obtain, for every $L>0$,
\[
 |g(y)|\lesssim_L\delta^{-d}\int\Bigl(1+\frac{|y-w|}{\delta}\Bigr)^{-L}|g(w)|\,dw\quad\text{for all }y\in\R^d.
\]
We integrate this bound along the segment $z+[a,a+1]e$. Let $\rho(w)=\dist(w,z+[a,a+1]e)$. For $w\in\R^d$ and $a\le t\le a+1$, we have $|z+te-w|\ge\rho(w)$ and, since $z\perp e$, also $|z+te-w|\ge|t-w\cdot e|$. Splitting $[a,a+1]$ according to whether $|t-w\cdot e|\le\rho(w)$, we obtain
\[
 \int_a^{a+1}\Bigl(1+\frac{|z+te-w|}{\delta}\Bigr)^{-L}dt\lesssim_L\delta\Bigl(1+\frac{\rho(w)}{\delta}\Bigr)^{1-L}\quad\text{for }L>1.
\]
Hence, by Tonelli's theorem,
\begin{equation}\label{eq:bourgain-tonelli}
 \int_a^{a+1}|g(z+te)|\,dt\lesssim_L\delta^{1-d}\int\Bigl(1+\frac{\rho(w)}{\delta}\Bigr)^{1-L}|g(w)|\,dw.
\end{equation}
To estimate the right-hand side, we group the points $w$ according to their distance from the segment. Let $S_k=\{w:\rho(w)\le2^k\delta\}$ for $k\ge0$. Decomposing $\R^d$ into $S_0$ and the shells $S_k\setminus S_{k-1}$, $k\ge1$, we obtain
\begin{equation}\label{eq:bourgain-shells}
 \int\Bigl(1+\frac{\rho(w)}{\delta}\Bigr)^{1-L}|g(w)|\,dw\lesssim_L\sum_{k\ge0}2^{-k(L-1)}\int_{S_k}|g|.
\end{equation}
It remains to bound $\int_{S_k}|g|$ by the Kakeya maximal function. The set $S_k$ lies in a cylinder of radius $2^k\delta$ and length $1+2^{k+1}\delta$ whose axis is parallel to $e$, and, since $\delta<1$, this cylinder is covered by at most $C_d2^{kd}$ tubes of length $1$ and radius $\delta$ whose axes are parallel to $e$. Each such tube $T$ satisfies
\[
 \int_T|g|\le\Leb^d(T)\,\Kak_\delta g(e)\lesssim_d\delta^{d-1}\Kak_\delta g(e),
\]
and hence
\[
 \int_{S_k}|g|\lesssim_d2^{kd}\delta^{d-1}\Kak_\delta g(e).
\]
Combining this bound with \eqref{eq:bourgain-tonelli} and \eqref{eq:bourgain-shells}, we obtain
\[
 \int_a^{a+1}|g(z+te)|\,dt\lesssim_L\delta^{1-d}\sum_{k\ge0}2^{-k(L-1)}\,2^{kd}\delta^{d-1}\,\Kak_\delta g(e)=\sum_{k\ge0}2^{-k(L-1-d)}\,\Kak_\delta g(e),
\]
and taking $L=d+2$ proves \eqref{eq:bourgain-local}.

Finally, we take $g=h_j$. Since $h_j\in L^1(\R^d)$ and $\widehat{h_j}$ is supported in $\{2^{j-1}\le|\xi|\le2^{j+1}\}$, estimate \eqref{eq:bourgain-local} applies to $h_j$, and it remains to pass from unit line segments to the entire line $z+\R e$. To this end, we divide $\R$ into the six intervals $[a,a+1]$, $a=-3,\dots,2$, and the set $\{|t|\ge3\}$, so that
\[
 |X_eh_j(z)|\le\int_\R|h_j(z+te)|\,dt\le\sum_{a=-3}^{2}\int_a^{a+1}|h_j(z+te)|\,dt+\int_{|t|\ge3}|h_j(z+te)|\,dt.
\]
The first term on the right-hand side is controlled by \eqref{eq:bourgain-local}: each of the six integrals in the sum is $\lesssim_d\Kak_\delta h_j(e)$. The second term is controlled by Lemma~\ref{lem:tail}: for $|t|\ge3$, we have $|z+te|\ge|t|\ge2$ since $z\perp e$, and hence
\[
 |h_j(z+te)|\lesssim_{d,N}\delta^N(1+|t|)^{-d-2}\norm h_{L^1}.
\]
Since $\int_\R(1+|t|)^{-d-2}\,dt<\infty$, integrating this bound over $|t|\ge3$ shows that the second term is $\lesssim_{d,N}\delta^N\norm h_{L^1}$. Consequently,
\[
 |X_eh_j(z)|\lesssim_d\Kak_\delta h_j(e)+C_{d,N}\delta^N\norm h_{L^1}
\]
uniformly in $z\in e^\perp$. Taking the supremum over $z\in e^\perp$ and then the $L^d(\Sph^{d-1})$ norm gives
\[
 \norm{\X h_j}_{L^d(\Sph^{d-1})}\lesssim_d\norm{\Kak_\delta h_j}_{L^d(\Sph^{d-1})}+C_{d,N}2^{-Nj}\norm h_{L^1},
\]
and \eqref{eq:kakeya}, with $\delta^{-\varepsilon}=2^{\varepsilon j}$, completes the proof.
\end{proof}

\subsection{Plane transforms and Frostman measures}\label{sec:plane}
We now turn to plane transforms, which allow us to apply Lemma~\ref{lem:maximal-line} to projections onto $l$-dimensional subspaces of $\R^m$. Let $1\le k<m$ and $V\in G(m,k)$. For $g\in L^1(\R^m)$, define the $(m-k)$-plane transform $g_{V^\perp}$ of $g$ by
\[
 g_{V^\perp}(z)
 =\int_{V^\perp}g(z+y)\,d\HH^{m-k}(y)\quad\text{for almost every }z\in V.
\]
By Fubini's theorem, $g_{V^\perp}$ is the density of the projection $(\Pi_V)_\#(g\,dx)$ with respect to $\HH^k\restr V$, and $\norm{g_{V^\perp}}_{L^1(V)}\le\norm g_{L^1(\R^m)}$. Moreover, if $g$ is a Schwartz function, then $g_{V^\perp}$ is also a Schwartz function on $V$.

Next, we relate plane transforms to the X-ray transform of Section~\ref{sec:xray}. Let $V\subset U$ be subspaces of $\R^m$ with $\dim U=\dim V+1$, and let $e\in U$ be a unit normal of $V$ in $U$, so that $V^\perp=U^\perp\oplus\R e$. For a Schwartz function $g$ on $\R^m$, Fubini's theorem gives
\begin{equation}\label{eq:plane-stages}
 g_{V^\perp}(z)=\int_\R g_{U^\perp}(z+te)\,dt=X_e(g_{U^\perp})(z)\quad\text{for all }z\in V,
\end{equation}
where $X_e$ denotes the X-ray transform in $U$. In other words, the density of the projection onto $V$ is the X-ray transform, within $U$, of the density of the projection onto $U$.

We then introduce the maximal plane transforms used in the proof of Proposition~\ref{prop:bounded-exceptional}. Let $h\in L^1(\R^m)$ be compactly supported, and fix $1\le l<m$. For $V\in G(m,l)$, we define the $j$-th maximal plane transform of $h$ by
\[
 M_jh(V)=\sup_{z\in V}|(h_j)_{V^\perp}(z)|,
\]
where $h_j=P_jh$, with $P_j$ as in Section~\ref{sec:LP} for $d=m$.

The supremum over $z\in V$ in the definition of $M_jh$ is what we need to obtain nonzero continuous densities, and hence nonempty interior. Bounds for the $L^2$ norms of $(h_j)_{V^\perp}$ would only show that $\Pi_V(\spt h)$ has positive Lebesgue measure. We use the following criterion, which turns bounds for $M_jh$ into continuous densities.

\begin{lemma}\label{lem:continuity}
Let $h\ge0$ be a nonzero, compactly supported function in $L^1(\R^m)$, and let $V\in G(m,l)$. If $\sum_{j\ge1}M_jh(V)<\infty$, then $V\in\mathcal A_h$.
\end{lemma}

\begin{proof}
Since
\[
 M_jh(V)=\sup_{z\in V}|(h_j)_{V^\perp}(z)|,
\]
the Weierstrass $M$-test shows that the series
\[
 F_V:=(P_{\le0}h)_{V^\perp}+\sum_{j\ge1}(h_j)_{V^\perp}
\]
converges uniformly on $V$. As a uniform limit of continuous functions, $F_V$ is continuous; indeed, since $h$ has compact support, $P_{\le0}h$ and $h_j$ are Schwartz functions, and so are the terms $(P_{\le0}h)_{V^\perp}$ and $(h_j)_{V^\perp}$. By linearity, the partial sums of this series are $(P_{\le J}h)_{V^\perp}$, $J\ge0$; by \eqref{eq:LP-identity} and the bound
\[
 \norm{g_{V^\perp}}_{L^1(V)}\le\norm g_{L^1(\R^m)},
\]
they also converge to $h_{V^\perp}$ in $L^1(V)$. Hence, $F_V=h_{V^\perp}$ almost everywhere, so $F_V$ is a continuous density of the projection $(\Pi_V)_\#(h\,dx)$. Since $h\ge0$ and $\int h\,dx>0$, this density is nonnegative and nonzero; moreover, it is supported in the compact set $\Pi_V(\spt h)$. Thus, $F_V$ satisfies the conditions in \eqref{eq:A-mu}, and $V\in\mathcal A_h$.
\end{proof}

By Lemma~\ref{lem:continuity}, to prove Proposition~\ref{prop:bounded-exceptional}, it suffices to show that $\sum_{j\ge1}M_jh(V)<\infty$ for all $V\in G(m,l)$ outside a set of small dimension. Through Lemma~\ref{lem:maximal-line}, we will bound the averages of $M_jh$ with respect to $\gamma_{m,l}$, but such bounds only control $\gamma_{m,l}$-almost every $V$, and subsets of $G(m,l)$ of Hausdorff dimension less than $D(m,l)$ have $\gamma_{m,l}$-measure zero. We therefore need bounds with respect to Frostman measures supported on $G(m,l)\setminus\mathcal A_h$. Lemma~\ref{lem:angular-frostman} below provides them: it bounds the averages of $M_jh$ with respect to a $t$-Frostman measure by those with respect to $\gamma_{m,l}$, at the cost of a factor $2^{j(D(m,l)-t)}$, which the decay in $j$ of the averages with respect to $\gamma_{m,l}$ absorbs when $t$ is close to $D(m,l)$. The factor comes from comparing the two measures on balls of radius $2^{-j}$ in $G(m,l)$, at which scale $M_jh$ is essentially constant as a function of $V$.

We remark that Peres and Schlag use the same principle, with a Frostman measure on the Grassmannian, to prove their exceptional-set estimate for orthogonal projections \cite[Proposition~6.1]{MR1749437}; see also the proof of \cite[Theorem~5.11]{MR3617376}. Their argument, however, relies on the Fourier representation of $L^2$ Sobolev norms of projections, which has no analogue for the $L^p$ averages of the maximal plane transforms $M_jh$; we therefore prove the next lemma by a different argument.

\begin{lemma}\label{lem:angular-frostman}
Let $1\le p<\infty$ and $0<t\le D(m,l)$, and let $\omega$ be a $t$-Frostman measure on $G(m,l)$.
Let $h\in L^1(\R^m)$ be supported in $B(0,1)$.
Then, for every $N>0$ and $j\ge1$,
\begin{align*}
 \int_{G(m,l)}M_jh(V)^p\,d\omega(V)
 \lesssim
 2^{j(D(m,l)-t)}
 \int_{G(m,l)}M_jh(V)^p\,d\gamma_{m,l}(V)+C_N2^{-Nj}\norm h_{L^1}^p.
 \end{align*}
The implicit constants depend on $m,l,p,t$ and $C_\omega$.
\end{lemma}

\begin{proof}
Fix $N>0$ and $j\ge1$, and set
\[
 \delta=2^{-j}\quad\text{and}\quad L=N+D(m,l)+mp+1.
\]
A subscript $N$, as in $\lesssim_N$ or $C_N$, indicates that a constant also depends on $N$.

\proofstep{1}{Passing to graph coordinates}
We first transfer $\omega$ to graph coordinates. By Section~\ref{sec:graph}, $G(m,l)$ is covered by finitely many images of $Q=[-R_0,R_0]^{(m-l)\times l}$, with $R_0=R_0(m,l)$, under graph charts over coordinate subspaces of $\R^m$. Hence, there are Borel sets $\mathcal P_1,\ldots,\mathcal P_K$ partitioning $G(m,l)$, each contained in such an image. Since $\omega=\sum_{i=1}^K\omega\restr\mathcal P_i$ and each $\omega\restr\mathcal P_i$ is again $t$-Frostman with constant $C_\omega$, it suffices to establish the desired estimate when $\omega$ is supported in one of these images. Permuting coordinates preserves the hypotheses of the lemma and both sides of this estimate, since such a permutation is an isometry of $\R^m$ that commutes with the Littlewood--Paley projections, whose multipliers are radial. We may therefore assume that the corresponding chart is the graph chart over $\R^l\times\{0\}^{m-l}$, whose graph coordinates are matrices in $\R^{(m-l)\times l}=\R^{D(m,l)}$ (Definition~\ref{def:graph}), so that $\omega$ is supported in $\{V_\mA:\mA\in Q\}$.

Let $\widetilde\omega$ be the pushforward of $\omega$ under $V_\mA\mapsto\mA$. As discussed in Section~\ref{sec:graph}, $\widetilde\omega$ is supported in $Q$ and satisfies the Frostman condition
\begin{equation}\label{eq:frostman-coords}
 \widetilde\omega(B(\mA,u))\lesssim u^t,
\end{equation}
for all $\mA\in\R^{(m-l)\times l}$ and $0<u\le1$.
Moreover, by compactness, $G(m,l)$ is a finite union of balls of radius $1$, each of $\omega$-measure at most $C_\omega$, so $\widetilde\omega(\R^{(m-l)\times l})=\omega(G(m,l))\lesssim1$.

Next, we compute the plane transforms of $h_j$, which define $M_jh$, in graph coordinates. Let $g=h_j$, a Schwartz function. We write points of $\R^m=\R^l\times\R^{m-l}$ as $(x,y)$; then, for $\mA\in\R^{(m-l)\times l}$,
\[
 V_\mA=\{(x,\mA x):x\in\R^l\}
 \quad\text{and}\quad
 V_\mA^\perp=\{(-\mA^Ty,y):y\in\R^{m-l}\}.
\]
Hence, the linear map $\psi_\mA\colon\R^{m-l}\to\R^m$ given by
\[
 \psi_\mA(y)=(-\mA^Ty,y)=\begin{pmatrix}-\mA^T\\ I\end{pmatrix}y
\]
maps $\R^{m-l}$ bijectively onto $V_\mA^\perp$, and its Jacobian is
\[
 J_\mA=\det\left(\begin{pmatrix}-\mA^T\\ I\end{pmatrix}^T\begin{pmatrix}-\mA^T\\ I\end{pmatrix}\right)^{1/2}=\det(I+\mA\mA^T)^{1/2}.
\]
For $x\in\R^l$, we let
\[
 q=(I+\mA^T\mA)x,
\]
which ranges over $\R^l$ as $x$ does, because $I+\mA^T\mA$ is invertible. The definition of the plane transform in Section~\ref{sec:plane}, the change of coordinates $w=\psi_\mA(y)$ on $V_\mA^\perp$ and the change of variables $y\mapsto y-\mA x$ give
\begin{equation}\label{eq:plane-transform-coords}
\begin{aligned}
 g_{V_\mA^\perp}(x,\mA x)
 &=\int_{V_\mA^\perp}g\bigl((x,\mA x)+w\bigr)\,d\HH^{m-l}(w)\\
 &=J_\mA\int_{\R^{m-l}}g(x-\mA^Ty,\mA x+y)\,dy
 =J_\mA\int_{\R^{m-l}}g(q-\mA^Ty,y)\,dy.
\end{aligned}
\end{equation}

\proofstep{2}{Reducing to the main term}
We split the last integral in \eqref{eq:plane-transform-coords} at $|y|=2$: for $\mA\in\R^{(m-l)\times l}$ and $q\in\R^l$, we define the main term $H_\mA(q)$ and the tail term $R_\mA(q)$ by
\[
 H_\mA(q):=\int_{|y|\le2}g(q-\mA^Ty,y)\,dy
 \quad\text{and}\quad
 R_\mA(q):=\int_{|y|>2}g(q-\mA^Ty,y)\,dy,
\]
so that, for all $\mA\in\R^{(m-l)\times l}$,
\begin{equation}\label{eq:Mj-coords}
 M_jh(V_\mA)=J_\mA\cdot\sup_{q\in\R^l}|H_\mA(q)+R_\mA(q)|.
\end{equation}
Because $J_\mA\lesssim1$ on $Q$, which contains the support of $\widetilde\omega$, the definition of $\widetilde\omega$ and \eqref{eq:Mj-coords} give
\begin{equation}\label{eq:split-H-R}
\begin{aligned}
 \int_{G(m,l)}M_jh(V)^p\,d\omega(V)
 &=\int M_jh(V_\mA)^p\,d\widetilde\omega(\mA)\\
 &\lesssim\int\sup_{q\in\R^l}|H_\mA(q)|^p\,d\widetilde\omega(\mA)
 +\int\sup_{q\in\R^l}|R_\mA(q)|^p\,d\widetilde\omega(\mA).
\end{aligned}
\end{equation}
We will show that the first term on the right-hand side of \eqref{eq:split-H-R} satisfies
\begin{equation}\label{eq:main-term}
 \int\sup_{q\in\R^l}|H_\mA(q)|^p\,d\widetilde\omega(\mA)
 \lesssim\delta^{t-D(m,l)}\int_{G(m,l)}M_jh(V)^p\,d\gamma_{m,l}(V)
 +C_N\delta^N\norm h_{L^1}^p.
\end{equation}

Assuming \eqref{eq:main-term}, we complete the proof as follows. For $|y|>2$, we have $|(q-\mA^Ty,y)|\ge|y|>2$, so Lemma~\ref{lem:tail}, with $L$ in place of $N$, gives, uniformly in $q\in\R^l$ and $\mA\in\R^{(m-l)\times l}$,
\begin{equation}\label{eq:tail}
 |R_\mA(q)|
 \lesssim_N\delta^L\norm h_{L^1}\int_{|y|>2}(1+|y|)^{-m-2}\,dy
 \lesssim_N\delta^L\norm h_{L^1}.
\end{equation}
Since $\widetilde\omega(\R^{(m-l)\times l})\lesssim1$ and, by the choice of $L$, $Lp>N$, the second term on the right-hand side of \eqref{eq:split-H-R} is $\lesssim_N\delta^N\norm h_{L^1}^p$. Inserting this bound and \eqref{eq:main-term} into \eqref{eq:split-H-R}, and using $\delta^{t-D(m,l)}=2^{j(D(m,l)-t)}$ and $\delta^N=2^{-Nj}$, we obtain the desired estimate. It remains to prove \eqref{eq:main-term}.

\proofstep{3}{Replacing $\gamma_{m,l}$ by Lebesgue measure}
Let $\Omega=(-R_0-1,R_0+1)^{(m-l)\times l}$, a neighborhood of $Q$ with $\dist(Q,\R^{(m-l)\times l}\setminus\Omega)=1$, where $\dist$ denotes the Euclidean distance in $\R^{(m-l)\times l}$. We will show the following estimate, whose right-hand side involves Lebesgue measure on $\Omega$ instead of $\widetilde\omega$:
\begin{equation}\label{eq:lebesgue-bound}
 \int\sup_{q\in\R^l}|H_\mA(q)|^p\,d\widetilde\omega(\mA)
 \lesssim\delta^{t-D(m,l)}\int_\Omega\sup_{q\in\R^l}|H_\mA(q)|^p\,d\mA
 +C_N\delta^N\norm h_{L^1}^p.
\end{equation}

Assuming \eqref{eq:lebesgue-bound}, we obtain \eqref{eq:main-term} as follows. The matrix $\mA\mA^T$ is positive semidefinite, so $J_\mA\ge1$, and \eqref{eq:Mj-coords} and \eqref{eq:tail} give, for every $\mA\in\R^{(m-l)\times l}$,
\[
 \sup_{q\in\R^l}|H_\mA(q)|
 \le J_\mA^{-1}M_jh(V_\mA)+\sup_{q\in\R^l}|R_\mA(q)|
 \le M_jh(V_\mA)+C_N\delta^L\norm h_{L^1}.
\]
Moreover, the density $\phi$ in \eqref{eq:graph-density}, applied to $G(m,l)$, is bounded below by a positive constant on the bounded set $\Omega$, so taking $F$ in \eqref{eq:graph-density} to be $(M_jh)^p$ times the indicator function of $\{V_\mA:\mA\in\Omega\}$ gives
\[
 \int_\Omega M_jh(V_\mA)^p\,d\mA
 \lesssim\int_\Omega M_jh(V_\mA)^p\,\phi(\mA)\,d\mA
 \le\int_{G(m,l)}M_jh(V)^p\,d\gamma_{m,l}(V).
\]
Inserting these two bounds into \eqref{eq:lebesgue-bound}, and using that $\Omega$ has finite measure, we obtain
\[
 \int\sup_{q\in\R^l}|H_\mA(q)|^p\,d\widetilde\omega(\mA)
 \lesssim\delta^{t-D(m,l)}\int_{G(m,l)}M_jh(V)^p\,d\gamma_{m,l}(V)
 +C_N\bigl(\delta^{Lp+t-D(m,l)}+\delta^N\bigr)\norm h_{L^1}^p.
\]
Since $p\ge1$ and $t>0$, the choice of $L$ gives $Lp+t-D(m,l)\ge L-D(m,l)>N$, so \eqref{eq:main-term} holds. It remains to prove \eqref{eq:lebesgue-bound}.

\proofstep{4}{Estimating the main term}
This step is based on the uncertainty principle: as a function of $\mA$, the main term $H_\mA(q)$ has Fourier support in a ball of radius $4\delta^{-1}$, so it is essentially constant at scale $\delta$.

To make this precise, for $\xi\in\R^l$ and $y\in\R^{m-l}$, let
\[
 \widehat g^{(1)}(\xi,y)=\int_{\R^l}g(x,y)\,e^{-2\pi i x\cdot\xi}\,dx
\]
be the Fourier transform of $g$ in the first variable. By Section~\ref{sec:LP}, $\widehat g$ vanishes outside the ball of radius $2\delta^{-1}$ centered at the origin; since $\widehat g^{(1)}$ is the inverse Fourier transform of $\widehat g$ in the second variable, $\widehat g^{(1)}(\xi,y)=0$ for $|\xi|>2\delta^{-1}$. Fourier inversion in the first variable and the identity $(\mA^Ty)\cdot\xi=\langle\mA,y\xi^T\rangle$ give
\begin{equation}\label{eq:H-fourier}
 H_\mA(q)
 =\int_{|y|\le2}\int_{|\xi|\le2\delta^{-1}}
 e^{2\pi i q\cdot\xi}\,e^{-2\pi i\langle\mA,y\xi^T\rangle}\,
 \widehat g^{(1)}(\xi,y)\,d\xi\,dy,
\end{equation}
in which the frequencies $y\xi^T\in\R^{(m-l)\times l}$ satisfy $|y\xi^T|\le|y||\xi|\le4\delta^{-1}$.

Choose a Schwartz function $\Theta$ on $\R^{(m-l)\times l}$ with $\widehat\Theta=1$ on $\{\zeta\in\R^{(m-l)\times l}:|\zeta|\le4\}$, and let
\[
 \Theta_\delta(\mA)=\delta^{-D(m,l)}\Theta(\mA/\delta),
\]
a function concentrated at scale $\delta$ with $\widehat{\Theta_\delta}(\zeta)=\widehat\Theta(\delta\zeta)=1$ for $|\zeta|\le4\delta^{-1}$. For such $\zeta$, the change of variables $\mA'\mapsto\mA-\mA'$ gives
\[
 \int_{\R^{(m-l)\times l}}\Theta_\delta(\mA-\mA')\,e^{-2\pi i\langle\mA',\zeta\rangle}\,d\mA'
 =e^{-2\pi i\langle\mA,\zeta\rangle}\,\widehat{\Theta_\delta}(-\zeta)
 =e^{-2\pi i\langle\mA,\zeta\rangle}.
\]
Applying this with $\zeta=y\xi^T$ in \eqref{eq:H-fourier} and using Fubini's theorem, we obtain
\begin{equation}\label{eq:reproducing}
 H_\mA(q)=\int_{\R^{(m-l)\times l}}\Theta_\delta(\mA-\mA')\,H_{\mA'}(q)\,d\mA',
\end{equation}
for all $\mA\in\R^{(m-l)\times l}$ and $q\in\R^l$.

Taking the supremum over $q\in\R^l$ in \eqref{eq:reproducing}, we deduce from H\"older's inequality with respect to the measure $|\Theta_\delta(\mA-\mA')|\,d\mA'$, whose total mass is $\norm\Theta_{L^1}$, that
\[
 \sup_{q\in\R^l}|H_\mA(q)|^p
 \lesssim\int_{\R^{(m-l)\times l}}|\Theta_\delta(\mA-\mA')|\sup_{q\in\R^l}|H_{\mA'}(q)|^p\,d\mA'.
\]
Integrating against $\widetilde\omega$ and using Tonelli's theorem gives
\begin{equation}\label{eq:H-average}
 \int\sup_{q\in\R^l}|H_\mA(q)|^p\,d\widetilde\omega(\mA)
 \lesssim\int_{\R^{(m-l)\times l}}\sup_{q\in\R^l}|H_{\mA'}(q)|^p
 \Bigl(\int|\Theta_\delta(\mA-\mA')|\,d\widetilde\omega(\mA)\Bigr)\,d\mA'.
\end{equation}
On the right-hand side of \eqref{eq:H-average}, $\widetilde\omega$ enters only through the inner integral, for which we will show that
\begin{equation}\label{eq:inner-integral}
\begin{aligned}
 \int|\Theta_\delta(\mA-\mA')|\,d\widetilde\omega(\mA)
 &\lesssim\delta^{t-D(m,l)}
 &&\text{for all }\mA'\in\R^{(m-l)\times l},\\
 \int|\Theta_\delta(\mA-\mA')|\,d\widetilde\omega(\mA)
 &\lesssim_N\delta^{L-D(m,l)}\bigl(1+\dist(\mA',Q)\bigr)^{-L}
 &&\text{for all }\mA'\notin\Omega.
\end{aligned}
\end{equation}

Assuming \eqref{eq:inner-integral}, we obtain \eqref{eq:lebesgue-bound} as follows. We split the integral over $\mA'$ in \eqref{eq:H-average} into $\Omega$ and its complement. On $\Omega$, we use the first part of \eqref{eq:inner-integral}. On the complement, we use the second part together with the crude bound
\[
 \sup_{q\in\R^l}|H_{\mA'}(q)|
 \le\Leb^{m-l}(B(0,2))\,\norm g_{L^\infty}
 \lesssim\delta^{-m}\norm h_{L^1},
\]
where the first inequality follows from the definition of $H_{\mA'}$, and the second from Young's convolution inequality applied to $g=\eta_\delta*h$, as $\norm{\eta_\delta}_{L^\infty}=\delta^{-m}\norm\eta_{L^\infty}$. Inserting these bounds into \eqref{eq:H-average} gives
\begin{align*}
 \int\sup_{q\in\R^l}|H_\mA(q)|^p\,d\widetilde\omega(\mA)
 &\lesssim\delta^{t-D(m,l)}\int_\Omega\sup_{q\in\R^l}|H_{\mA'}(q)|^p\,d\mA'\\
 &+C_N\delta^{L-D(m,l)-mp}\norm h_{L^1}^p
 \int_{\R^{(m-l)\times l}}\bigl(1+\dist(\mA',Q)\bigr)^{-L}\,d\mA'.
\end{align*}
The last integral is finite because $L>D(m,l)$, and $\delta^{L-D(m,l)-mp}\le\delta^N$ since $0<\delta<1$ and, by the choice of $L$, $L-D(m,l)-mp>N$. Hence, \eqref{eq:lebesgue-bound} holds.

It remains to prove \eqref{eq:inner-integral}. Both parts rest on the rapid decay of $\Theta$: for every $L'>0$ and $\mA,\mA'\in\R^{(m-l)\times l}$,
\begin{equation}\label{eq:theta-decay}
 \delta^{D(m,l)}|\Theta_\delta(\mA-\mA')|
 \lesssim_{L'}\bigl(1+\delta^{-1}|\mA-\mA'|\bigr)^{-L'}.
\end{equation}
\begin{enumerate}
\item \emph{The first part of \eqref{eq:inner-integral}.} Let $\mA'\in\R^{(m-l)\times l}$. We apply \eqref{eq:theta-decay} with $L'=D(m,l)+1$, which exceeds $t$, and decompose $\R^{(m-l)\times l}$ into the ball $\{\mA:|\mA-\mA'|\le\delta\}$ and the shells $S_k=\{\mA:2^k\delta<|\mA-\mA'|\le2^{k+1}\delta\}$, $k\ge0$. On this ball, the right-hand side of \eqref{eq:theta-decay} is at most $1$, and \eqref{eq:frostman-coords} bounds its $\widetilde\omega$-measure by a constant times $\delta^t$. On $S_k$, the right-hand side is at most $2^{-kL'}$. If $2^{k+1}\delta\le1$, then \eqref{eq:frostman-coords} gives $\widetilde\omega(S_k)\lesssim(2^{k+1}\delta)^t$. Otherwise, $2^k>(2\delta)^{-1}$, and, as \eqref{eq:frostman-coords} applies only to radii at most $1$, we use $\widetilde\omega(S_k)\le\widetilde\omega(\R^{(m-l)\times l})\lesssim1$ instead. Summing these bounds yields
\[
 \int|\Theta_\delta(\mA-\mA')|\,d\widetilde\omega(\mA)
 \lesssim\delta^{-D(m,l)}\Bigl(\delta^t+\delta^t\sum_{k\ge0}2^{k(t-L')}
 +\sum_{k:\,2^k>(2\delta)^{-1}}2^{-kL'}\Bigr)
 \lesssim\delta^{t-D(m,l)},
\]
where the last step uses $L'>t$ and $0<\delta<1$.
\item \emph{The second part of \eqref{eq:inner-integral}.} Let $\mA'\notin\Omega$. Every $\mA\in Q$ satisfies $|\mA-\mA'|\ge\dist(\mA',Q)\ge1$, and hence $|\mA-\mA'|\ge(1+\dist(\mA',Q))/2$. Since $\widetilde\omega$ is supported in $Q$, \eqref{eq:theta-decay} with $L'=L$ gives
\begin{align*}
 \int|\Theta_\delta(\mA-\mA')|\,d\widetilde\omega(\mA)
 &\lesssim_N\delta^{-D(m,l)}\int_Q\bigl(\delta^{-1}|\mA-\mA'|\bigr)^{-L}\,d\widetilde\omega(\mA)\\
 &\lesssim_N\delta^{L-D(m,l)}\bigl(1+\dist(\mA',Q)\bigr)^{-L}.
\end{align*}
\end{enumerate}
This completes the proof.
\end{proof}

\subsection{Proof of Proposition~\ref{prop:bounded-exceptional}}\label{sec:proof-bounded-main}
Finally, we prove Proposition~\ref{prop:bounded-exceptional}. For each $j$, we first bound the averages of $(M_jh)^{l+1}$ with respect to $\gamma_{m,l}$ by averaging over the subspaces $V$ contained in each $U\in G(m,l+1)$. By \eqref{eq:plane-stages}, this reduces the bound to Lemma~\ref{lem:maximal-line} in $U$, followed by an $L^2$--$L^\infty$ interpolation: the $L^\infty$ factor is controlled by $\norm h_{L^\infty}$, and the averaged $L^2$ factor by \eqref{eq:grassmann-polar} and the Sobolev regularity of $h$. To bound the dimension of $G(m,l)\setminus\mathcal A_h$, we argue by contradiction: if it exceeds the bound in Proposition~\ref{prop:bounded-exceptional}, then Frostman's lemma gives a nonzero $t$-Frostman measure $\omega$ supported on $G(m,l)\setminus\mathcal A_h$, for some $t$ larger than this bound. Lemma~\ref{lem:angular-frostman} transfers the bounds above to $\omega$; like Lemma~\ref{lem:maximal-line}, it relies on Lemma~\ref{lem:tail}. Summing over $j$ then gives $\sum_{j\ge1}M_jh(V)<\infty$ for $\omega$-almost every $V$, so, by Lemma~\ref{lem:continuity}, $\omega$-almost every $V$ lies in $\mathcal A_h$, which is impossible. We now carry out these steps in detail.

\begin{proof}
Since translations and dilations of $h$ affect neither the hypotheses of the proposition nor the set $\mathcal A_h$, we may assume that $\spt h\subset B(0,1)$, so that Lemmas~\ref{lem:maximal-line} and~\ref{lem:angular-frostman} apply.

We start with the averages with respect to $\gamma_{m,l}$. Averaging over $V\in G(m,l)$ is the same as first averaging over the subspaces $V$ contained in a fixed $U\in G(m,l+1)$ and then averaging over $U$: for every nonnegative Borel function $\Phi$ on $G(m,l)$,
\[
 \int_{G(m,l)}\Phi(V)\,d\gamma_{m,l}(V)
 =\int_{G(m,l+1)}\left[\int_{G(U,l)}\Phi(V)\,d\gamma_{U,l}(V)\right]\,d\gamma_{m,l+1}(U);
\]
see \cite[Corollary~4.4]{MR2081440}. Taking $\Phi=(M_jh)^{l+1}$, we obtain
\begin{align}\label{appGrass}
     \int_{G(m,l)}
 M_jh(V)^{l+1}\,d\gamma_{m,l}(V)&=\int_{G(m,l+1)}\left[\int_{G(U,l)}M_jh(V)^{l+1}\,d\gamma_{U,l}(V)\right]\,d\gamma_{m,l+1}(U).
\end{align}
For each $U\in G(m,l+1)$, let $f_U=h_{U^\perp}$. 
Then 
\[
 \spt f_U\subset B(0,1)\cap U,\quad
 \norm{f_U}_{L^1(U)}=\norm h_{L^1(\R^m)}
 \quad\text{and}\quad
\norm{f_U}_{L^\infty(U)}\lesssim_m\norm h_{L^\infty(\R^m)}.
\]
Since, for $g\in L^1(\R^m)$, the Fourier transform of $g_{U^\perp}$
is the restriction of $\widehat g$ to $U$, we have, for each $j\ge1$,
\begin{align}\label{projequ}
(h_j)_{U^\perp}=P_j^U\bigl(h_{U^\perp}\bigr)=P_j^Uf_U.
\end{align}

Fix $U\in G(m,l+1)$, and identify $U$ with $\R^{l+1}$ through an orthonormal basis; accordingly, for a unit vector $e\in U$, $e^\perp$ denotes the orthogonal complement of $e$ in $U$.
For each $V\in G(U,l)$, let $e\in U$ be a unit normal of $V$ in $U$, so that $V=e^\perp$. Since $h_j$ is a Schwartz function, \eqref{eq:plane-stages} and \eqref{projequ} give
\[
 (h_j)_{V^\perp}=X_e(P_j^Uf_U)\ \text{on }V,\quad\text{and hence}\quad M_jh(V)=\X(P_j^Uf_U)(e).
\]
The map $e\mapsto e^\perp$ from the unit sphere $\Sph^l$ of $U$ onto $G(U,l)$ is two-to-one and pushes $\sigma_l$ forward to an orthogonally invariant probability measure on $G(U,l)$, which must be $\gamma_{U,l}$. Thus,
\[
 \int_{G(U,l)}M_jh(V)^{l+1}\,d\gamma_{U,l}(V)
 =\norm{\X(P_j^Uf_U)}_{L^{l+1}(\Sph^l)}^{l+1}.
\]
Since $\spt f_U\subset B(0,1)\cap U$, Lemma~\ref{lem:maximal-line} applies to $f_U$ with $d=l+1$. Raising its estimate to the $(l+1)$-th power, using $\norm{f_U}_{L^1(U)}=\norm h_{L^1(\R^m)}$, and averaging over $U\in G(m,l+1)$, we obtain from \eqref{appGrass} that
\begin{align}\label{eq:bounded-plane-start}
     &\int_{G(m,l)}
 M_jh(V)^{l+1}\,d\gamma_{m,l}(V)\notag\\& \qquad\lesssim_{\varepsilon,N}
 2^{\varepsilon j(l+1)}
 \int_{G(m,l+1)}
 \norm{P_j^Uf_U}_{L^{l+1}}^{l+1}\,d\gamma_{m,l+1}(U)+2^{-N(l+1)j}\norm h_{L^1}^{l+1}.
\end{align}

We next estimate the integral on the
right-hand side of
\eqref{eq:bounded-plane-start}.
Since the kernels of $P_j^U$
have uniformly bounded $L^1$ norms, we have, by Young's convolution inequality,
\[
 \norm{P_j^Uf_U}_{L^\infty}
 \lesssim\norm{f_U}_{L^\infty}
 \lesssim_m\norm h_{L^\infty},
\]
and hence, since $l+1\ge2$,
\begin{align*}
\norm{P_j^Uf_U}_{L^{l+1}}^{l+1}
 \le
 \norm{P_j^Uf_U}_{L^\infty}^{l-1}
 \norm{P_j^Uf_U}_{L^2}^2\lesssim
 \norm h_{L^\infty}^{l-1}
 \norm{P_j^Uf_U}_{L^2}^2.
\end{align*}
It therefore remains to estimate the
average of the $L^2$ norms.
By Plancherel's theorem, \eqref{projequ} and the
integration formula
\eqref{eq:grassmann-polar}, we have
\begin{align*}
\int_{G(m,l+1)}
 \norm{P_j^Uf_U}_{L^2}^{2}\,d\gamma_{m,l+1}(U)
 \simeq\int_{\R^m}
 |\widehat{h_j}(\xi)|^2
 |\xi|^{(l+1)-m}\,d\xi\simeq \int_{\R^m}
 |\widehat{h_j}(\xi)|^2
 2^{-j(m-l-1)}\,d\xi,
\end{align*}
where the last step uses that $\widehat{h_j}$ is supported where $|\xi|\simeq2^j$. Since
\[
 \int|\widehat{h_j}|^2\,d\xi\lesssim2^{-2ja}\norm h_{H^a}^2,
\]
we obtain
\begin{align}
\int_{G(m,l+1)}
 \norm{P_j^Uf_U}_{L^2}^{2}\,d\gamma_{m,l+1}(U)\lesssim
 2^{-j(m-l-1+2a)}\norm h_{H^a}^2.
 \label{eq:bounded-plane-l2}
\end{align}
Combining \eqref{eq:bounded-plane-start}
with \eqref{eq:bounded-plane-l2} and the $L^2$--$L^\infty$ interpolation,
we conclude that
\begin{align}
 &\int_{G(m,l)}
 M_jh(V)^{l+1}\,d\gamma_{m,l}(V)\notag\\
 &\qquad\lesssim_{\varepsilon,N}
 2^{-j(m-l-1+2a-\varepsilon(l+1))}
 \norm h_{L^\infty}^{l-1}
 \norm h_{H^a}^2
 +2^{-N(l+1)j}\norm h_{L^1}^{l+1}.
 \label{eq:bounded-plane-estimate}
\end{align}

With \eqref{eq:bounded-plane-estimate} in hand, we now bound the dimension of $G(m,l)\setminus\mathcal A_h$ by passing to a Frostman measure. Suppose, for a contradiction, that
\[
 \dimH\bigl(G(m,l)\setminus\mathcal A_h\bigr)>D(m,l)-(m-l-1+2a).
\]
The right-hand side equals $(l-1)(m-l)+1-2a$, which is positive because $a<1/2$. Since $\mathcal A_h$ is Borel, Frostman's lemma therefore gives a nonzero $t$-Frostman measure $\omega$ supported on $G(m,l)\setminus\mathcal A_h$, for some
\[
 0<t\le D(m,l)\quad\text{with}\quad t>D(m,l)-(m-l-1+2a).
\]
By Lemma~\ref{lem:angular-frostman} with $p=l+1$ and \eqref{eq:bounded-plane-estimate}, for each $N>0$ and $j\ge1$,
\begin{align*}
 &\int_{G(m,l)}M_jh(V)^{l+1}\,d\omega(V)\\
&\qquad\lesssim_{\varepsilon,N}
 2^{-j(m-l-1+2a-(D(m,l)-t)-\varepsilon(l+1))}
 \norm h_{L^\infty}^{l-1}\norm h_{H^a}^2\\
&\qquad\qquad+2^{-j(N(l+1)-(D(m,l)-t))}\norm h_{L^1}^{l+1}
 +2^{-Nj}\norm h_{L^1}^{l+1}.
\end{align*}
Here, the second term on the right-hand side comes from the error term of \eqref{eq:bounded-plane-estimate}, multiplied by the factor $2^{j(D(m,l)-t)}$ from Lemma~\ref{lem:angular-frostman}, and the last term comes from the error term of Lemma~\ref{lem:angular-frostman}. Since $N>0$ is arbitrary, these two error terms are negligible once we fix $N>0$ with $N(l+1)-(D(m,l)-t)>0$. Moreover, since $t>D(m,l)-(m-l-1+2a)$,
we may choose $\varepsilon>0$ sufficiently
small so that
\[
 0<\varepsilon(l+1)<m-l-1+2a-(D(m,l)-t).
\]
Then the exponents of $2^{-j}$ in all three terms on the right-hand side are positive.
Therefore, taking $(l+1)$-th roots and summing
over $j\ge1$, we obtain
\[
 \sum_{j\ge1}\norm{M_jh}_{L^{l+1}(\omega)}<\infty.
\]

We now derive the contradiction. By the triangle inequality in $L^{l+1}(\omega)$,
\[
 \norm{\sum_{j\ge1}M_jh}_{L^{l+1}(\omega)}\le\sum_{j\ge1}\norm{M_jh}_{L^{l+1}(\omega)}<\infty,
\]
so $\sum_{j\ge1}M_jh(V)<\infty$ for $\omega$-almost every $V\in G(m,l)$. By Lemma~\ref{lem:continuity}, $\omega$-almost every $V\in G(m,l)$ lies in $\mathcal A_h$, so $\omega\bigl(G(m,l)\setminus\mathcal A_h\bigr)=0$. This contradicts the fact that $\omega$ is a nonzero measure supported on $G(m,l)\setminus\mathcal A_h$, and the proof is complete.
\end{proof}


\section{Sharpness of the exceptional-set estimate}\label{sec:5}

We prove Theorem~\ref{thm:sharpness} in this section. When $s$ is an integer, the lower bound in Theorem~\ref{thm:sharpness} can alternatively be derived from a known example of Mattila~\cite[Example~11.5]{MR3617376}, a planar set whose projections onto all lines have empty interior, by taking its product with a cube. We give the details at the end of this section, in Example~\ref{ex:integer}, and explain in Remark~\ref{rem:noninteger} why this approach does not extend directly to noninteger $s$.

Our proof treats all $s$ at once; for noninteger $s$, it relies on another construction of Mattila, which concerns projections of Lebesgue measure zero. Falconer~\cite{MR0673510} proved the following bound; see also \cite[Corollary~5.12(b)]{MR3617376}. If $E\subset\R^n$ is a Borel set with $\dimH E=s>l$, then
\begin{equation}\label{eq:falconer}
 \dimH\{V\in G(n,l):\HH^l(\Pi_V(E))=0\}\le l(n-l)+l-s.
\end{equation}
Since $s>l$, the right-hand side is less than $l(n-l)$, the dimension of $G(n,l)$. Thus, \eqref{eq:falconer} strengthens the Marstrand--Mattila theorem \eqref{Marstrand--Mattila}, which states that $\Pi_V(E)$ has positive Lebesgue measure for $\gamma_{n,l}$-almost every $V\in G(n,l)$. For every $l<s<n$, Mattila's construction \cite[Example~5.13]{MR3617376} gives a compact set $E\subset\R^n$ with $\dimH E=s$ for which equality holds in \eqref{eq:falconer}. We only need the case of lines in the plane, which we state as Lemma~\ref{lem:mattila-example} below. For $c\in\R$, define $\pi_c\colon\R^2\to\R$ by
\[
 \pi_c(x):=x_1+cx_2=\langle x,(1,c)\rangle,
\]
where $(x_1,x_2)\in\R^2$, so that, up to a constant factor, $\pi_c$ is the projection onto the line $\R(1,c)$.

\begin{lemma}\label{lem:mattila-example}
Let $1\le t<2$. There exist a compact set
$\Sigma\subset[0,1]^2$ and a Borel set $\Gamma\subset[0,1]$ such that
\[
 \dimH \Sigma=t,\quad \dimH \Gamma=2-t
 \quad\text{and}\quad \Leb^1(\pi_c(\Sigma))=0\ \text{for every }c\in \Gamma.
\]
\end{lemma}

For $1<t<2$, Lemma~\ref{lem:mattila-example} is, after interchanging the coordinates, the case $n=2$, $l=1$ of Mattila's construction: the relation $\dimH\Sigma+\dimH\Gamma=2$ corresponds to equality in \eqref{eq:falconer}. In the plane, this construction is a modification of an example of Kaufman and Mattila~\cite{MR0407248}; see \cite[Section~6]{MR1749437} and \cite[Section~5.4]{MR3617376}. When $t=1$, we take $\Sigma=\Sigma_0\times\{0\}$ and $\Gamma=[0,1]$, where $\Sigma_0\subset[0,1]$ is a compact set of Lebesgue measure zero with $\dimH\Sigma_0=1$; then $\pi_c(\Sigma)=\Sigma_0$ for every $c\in\R$. For example, we may take
\[
 \Sigma_0=\{0\}\cup\bigcup_{j=1}^{\infty}2^{-j}C_{d_j}
\]
with $d_j\nearrow1/2$, where, for $0<d<1/2$, $C_d\subset[0,1]$ is the symmetric Cantor set with dissection ratio $d$, whose Hausdorff dimension is $\log2/\log(1/d)$ \cite[Section~8.1]{MR3617376}.

A first attempt to prove Theorem~\ref{thm:sharpness} is to take $E$ from Mattila's construction, so that equality holds in \eqref{eq:falconer}. Since a set of Lebesgue measure zero has empty interior, this gives
\[
 \dimH\Bad_l(E)\ge l(n-l)+l-s,
\]
which falls short of the bound $l(n-l)+l+1-s$ in Theorem~\ref{thm:sharpness} by $1$. We close this gap by using Lemma~\ref{lem:mattila-example} with $t=\lceil s\rceil+1-s$ in a dual way. The proof consists of the following two steps.
\begin{enumerate}
\item With $\Sigma$ and $\Gamma$ given by Lemma~\ref{lem:mattila-example}, we construct a compact set $K\subset\R^3$ of dimension $4-t$ that projects with empty interior onto every line $\R(x,1)$, $x\in\Sigma$. The construction dualizes the lemma by exchanging the roles of $\Sigma$ and $\Gamma$: the points of $\Sigma$ give directions in $\R^3$, and the elements of $\Gamma$ give planes, whose union has dimension $2+\dimH\Gamma=4-t$. From each plane, we remove the points $w$ with $\langle w,(x,1)\rangle\in\Q$ for some $x\in\Sigma$. Since $\Q$ is dense, the remaining set projects with empty interior onto each line $\R(x,1)$. In each plane, the removed points form a union of lines, which has Lebesgue measure zero by the lemma, so the dimension is still $4-t$. In this way, the sharpness of Falconer's bound \eqref{eq:falconer} for projections onto lines in the plane becomes the sharpness of the Peres--Schlag bound \eqref{Peres--Schlag} for projections onto lines in $\R^3$.
\item We pass from lines in $\R^3$ to $l$-dimensional subspaces of $\R^n$ by embedding the product of $K$ with a cube into $\R^n$. The resulting compact set $E$ has dimension $s$, and it projects with empty interior onto many lines, which come from the lines $\R(x,1)$, $x\in\Sigma$. Hence, it projects with empty interior onto every $l$-dimensional subspace containing one of these lines, and a dimension count gives the lower bound in Theorem~\ref{thm:sharpness}.
\end{enumerate}

We remark that the first step is the heart of the construction; it combines two classical ideas. One is the duality between points and lines introduced by Besicovitch~\cite{MR0171896}; see also \cite[Sections~11.1 and~11.6]{MR3617376}. The other comes from Mattila's example \cite[Example~11.5]{MR3617376}, which removes from $\R^2$ all rational translates of a set of Lebesgue measure zero containing a whole line in every direction; see also \cite[Section~6]{MR1749437} and \cite[Proposition~1.9]{HLS}. We now carry out the construction in detail.

\begin{proof}[Proof of Theorem~\ref{thm:sharpness}]
Set $t=\lceil s\rceil+1-s$. Since $l+1<s\le n$, we have $1\le t<2$, with $t=1$ when $s$ is an integer, and $l+2\le\lceil s\rceil\le n$. Let $\Sigma$ and $\Gamma$ be given by Lemma~\ref{lem:mattila-example}.

In both steps below, we use the following formula for the Hausdorff dimension of the product of a set with a cube:
\begin{equation}\label{eq:product-cube}
 \dimH(X\times[0,1]^k)=\dimH X+k
\end{equation}
for every Borel set $X$ in a Euclidean space and every integer $k\ge0$; see \cite[Corollary~7.4]{MR2118797}. Since isometries preserve Hausdorff dimension, \eqref{eq:product-cube} remains valid if the coordinates are permuted or the cube is translated.

\proofstep{1}{Dualizing Lemma~\ref{lem:mattila-example}}
In this step, we construct a compact set $K\subset\R^3$ with $\dimH K=4-t$ such that, for all $w\in K$ and $x\in\Sigma$,
\begin{equation}\label{eq:compact-avoidance}
 \langle w,(x,1)\rangle\notin\Q\setminus\{0\}.
\end{equation}
Here, we allow the value $0$, since $K$ will contain the point $0$. Since $\Q\setminus\{0\}$ is dense, \eqref{eq:compact-avoidance} implies that the projection of $K$ onto each line $\R(x,1)$, $x\in\Sigma$, has empty interior. These lines form a family of dimension $\dimH\Sigma=t$. When $n=3$, we have $l=1$, $s=4-t$ and $l(n-l)+l+1-s=t$, so Theorem~\ref{thm:sharpness} already holds with $E=K$.

We first construct a Borel set $\widetilde K\subset\R^3$ with these properties, apart from compactness, using the map $\Phi\colon\R^3\to\R^3$ given by
\[
 \Phi(u,c,z)=u(1,c,0)+z(0,0,1)=(u,uc,z).
\]
For fixed $c$, the points $\Phi(u,c,z)$, $u,z\in\R$, form the plane $W_c$ spanned by $(1,c,0)$ and $(0,0,1)$. In these coordinates, for each $(u,c,z)\in\R^3$ and $x\in\R^2$,
\begin{equation}\label{eq:duality}
 \bigl\langle\Phi(u,c,z),(x,1)\bigr\rangle=z+u\,\pi_c(x).
\end{equation}
This identity expresses the duality outlined before the proof: the points $x\in\Sigma$ give the directions $(x,1)$, and the elements $c\in\Gamma$ give the planes $W_c$. We set
\[
 \Omega=\{(u,c,z)\in[1,2]\times\Gamma\times[0,1]:(z+u\pi_c(\Sigma))\cap\Q=\varnothing\}
 \quad\text{and}\quad
 \widetilde K=\Phi(\Omega),
\]
so that, by \eqref{eq:duality}, \eqref{eq:compact-avoidance} holds with $\widetilde K$ in place of $K$. Since $\Sigma$ is compact and $\Gamma$ is Borel, $\Omega$ is a Borel set, and since $\Phi$ restricts to a homeomorphism of $(0,\infty)\times\R^2$ onto itself, so is $\widetilde K$.

We next show that $\dimH\widetilde K=4-t$. As $\widetilde K=\Phi(\Omega)$ and $\Omega\subset[1,2]\times[0,1]^2$, on which $\Phi$ is bi-Lipschitz with inverse $(w_1,w_2,w_3)\mapsto(w_1,w_2/w_1,w_3)$, we have $\dimH\widetilde K=\dimH\Omega$. It therefore suffices to show that $\dimH\Omega=4-t$. We note that $\dimH\Omega\le4-t$, since $\Omega$ is contained in $[1,2]\times\Gamma\times[0,1]$, which has dimension $\dimH\Gamma+2=4-t$ by \eqref{eq:product-cube}.

For the reverse inequality, we first show that $\Omega$ contains almost every point of each rectangle $[1,2]\times\{c\}\times[0,1]$, $c\in\Gamma$, that is,
\begin{equation}\label{eq:full-slices}
 \Leb^2\bigl(\{(u,z)\in[1,2]\times[0,1]:(u,c,z)\notin\Omega\}\bigr)=0
 \quad\text{for every }c\in\Gamma.
\end{equation}
Indeed, by the definition of $\Omega$, for $c\in\Gamma$ and $u\in[1,2]$, the points $z\in[0,1]$ with $(u,c,z)\notin\Omega$ lie in the union of the rational translates $q-u\pi_c(\Sigma)$, $q\in\Q$. This union has Lebesgue measure zero, as $\pi_c(\Sigma)$ does by Lemma~\ref{lem:mattila-example}, so \eqref{eq:full-slices} follows from Fubini's theorem. To turn \eqref{eq:full-slices} into a lower bound for $\dimH\Omega$, we combine a Frostman measure on $\Gamma$ with Lebesgue measure in the variables $u$ and $z$. Let $0<\beta<2-t$. By Frostman's lemma, there is a $\beta$-Frostman probability measure $\nu$ supported on $\Gamma$, and we set
\[
 \lambda=(\Leb^1\restr[1,2])\times\nu\times(\Leb^1\restr[0,1]).
\]
By Fubini's theorem and \eqref{eq:full-slices}, $\lambda(\R^3\setminus\Omega)=0$, so $\lambda(\Omega)=1$. We also note that $\lambda$ is $(2+\beta)$-Frostman: every ball $B$ of radius $0<r\le1$ is contained in a product of three intervals of length $2r$, so
\[
 \lambda(B)\le2r\cdot C_\nu r^\beta\cdot2r\lesssim r^{2+\beta}.
\]
Applying the mass distribution principle \cite[Mass distribution principle~4.2 and the remark after it]{MR2118797} to $\lambda$, we obtain $\dimH\Omega\ge2+\beta$. Letting $\beta\to2-t$ gives $\dimH\Omega\ge4-t$.

Finally, since $\widetilde K$ need not be compact, we obtain $K$ from $\widetilde K$. As $\widetilde K$ is Borel, Frostman's lemma gives compact sets $K_j\subset\widetilde K$, $j\ge1$, with $\dimH K_j\to4-t$, and we set
\[
 K=\{0\}\cup\bigcup_{j=1}^\infty2^{-j}K_j.
\]
Since $\widetilde K$ is bounded, there is $R>0$ with $2^{-j}K_j\subset B(0,2^{-j}R)$ for every $j$, so every limit point of $K$ is either $0$ or a point of one of the compact sets $2^{-j}K_j$. Hence, $K$ is closed and thus compact. As dilations preserve Hausdorff dimension and the Hausdorff dimension of a countable union of sets is the supremum of their dimensions, $\dimH K=\sup_j\dimH K_j=4-t$. It remains to check that $K$ satisfies \eqref{eq:compact-avoidance}. As this is trivial for the point $0$, let $w\in K_j$ for some $j\ge1$, and let $x\in\Sigma$. Then
\[
 \langle2^{-j}w,(x,1)\rangle=2^{-j}\langle w,(x,1)\rangle\notin\Q\setminus\{0\},
\]
because $\langle w,(x,1)\rangle\notin\Q\setminus\{0\}$ by \eqref{eq:compact-avoidance} for $\widetilde K$, and $2^{-j}$ is rational.

\proofstep{2}{Passing from lines to subspaces}
In this step, we construct a compact set $E\subset\R^n$ with $\dimH E=s$ such that $\dimH\Bad_l(E)\ge l(n-l)+l+1-s$, which finishes the proof. We first define $E$ by embedding the product of $K$ with a cube into $\R^n$, as outlined before the proof:
\[
 E=K\times[0,1]^{\lceil s\rceil-3}\times\{0\}^{n-\lceil s\rceil}
 \subset\R^3\times\R^{\lceil s\rceil-3}\times\R^{n-\lceil s\rceil}=\R^n,
\]
where $[0,1]^0$, $\{0\}^0$ and $\R^0$ are understood as points. Then $E$ is compact, and \eqref{eq:product-cube} gives $\dimH E=(4-t)+(\lceil s\rceil-3)=s$.

To bound $\dimH\Bad_l(E)$ from below, we use the key idea of this step: if $E$ projects with empty interior onto a line, then the same holds for every $l$-dimensional subspace containing this line. In other words,
\begin{equation}\label{eq:lines-to-subspaces}
 L\in\Bad_1(E)\ \text{and}\ L\subset V\in G(n,l)\quad\text{imply that}\quad V\in\Bad_l(E).
\end{equation}
Indeed, since $L\subset V$, we have $\Pi_L=\Pi_L\circ\Pi_V$, and the restriction of $\Pi_L$ to $V$ is a linear map of $V$ onto $L$, so it maps open subsets of $V$ to open subsets of $L$. Hence, if $\Pi_V(E)$ contained a nonempty open subset $O$ of $V$, then $\Pi_L(E)$ would contain the nonempty open set $\Pi_L(O)$, contradicting $L\in\Bad_1(E)$.

Thus, each line $L\in\Bad_1(E)$ yields a family of subspaces in $\Bad_l(E)$, namely those containing $L$. Every $V\in G(n,l)$ containing $L$ splits as $V=L\oplus(V\cap L^\perp)$, so the map $V\mapsto V\cap L^\perp$ identifies this family with the Grassmannian $G(L^\perp,l-1)$, which has dimension $D(n-1,l-1)=(l-1)(n-l)$. Since $(n+1-s)+(l-1)(n-l)=l(n-l)+l+1-s$, a dimension count suggests looking for a family of lines in $\Bad_1(E)$ of dimension $n+1-s$.

We now show that the lines $\R v_{x,y}$ form such a family, where, for $x\in\Sigma$ and $y\in\R^{n-\lceil s\rceil}$,
\[
 v_{x,y}=(x,1,0,y)\in\R^2\times\R\times\R^{\lceil s\rceil-3}\times\R^{n-\lceil s\rceil}=\R^n.
\]
Every $w\in E$ has the form $(w',w'',0)$ with $w'\in K$ and $w''\in[0,1]^{\lceil s\rceil-3}$, so
\[
 \langle w,v_{x,y}\rangle=\langle w',(x,1)\rangle.
\]
By \eqref{eq:compact-avoidance}, the set $\{\langle w,v_{x,y}\rangle:w\in E\}$ contains no point of the dense set $\Q\setminus\{0\}$, and so has empty interior, as does the projection of $E$ onto $\R v_{x,y}$; that is, $\R v_{x,y}\in\Bad_1(E)$. These lines form a family of dimension $\dimH\Sigma+(n-\lceil s\rceil)=n+1-s$, and, by \eqref{eq:lines-to-subspaces}, every $V\in G(n,l)$ containing one of them lies in $\Bad_l(E)$.

Finally, we show that these subspaces form a set of dimension at least $l(n-l)+l+1-s$, by making the dimension count above precise in graph coordinates. To parametrize them, we split each $v_{x,y}$ into a fixed vector and a variable part. Let $e_3$ be the third coordinate vector of $\R^n$. In the decomposition $\R^n=\R^2\times\R\times\R^{\lceil s\rceil-3}\times\R^{n-\lceil s\rceil}$ used for $v_{x,y}$, we have
\[
 e_3=(0,1,0,0)
 \quad\text{and}\quad
 v_{x,y}=e_3+(x,0,0,y).
\]
Since $\lceil s\rceil\ge l+2$, we can choose an $(l-1)$-dimensional coordinate subspace $V_1$ of $\R^{\lceil s\rceil-3}$. Then $V_0=\R e_3\oplus V_1$ is an $l$-dimensional coordinate subspace that contains $e_3$ and is orthogonal to all the variable parts $(x,0,0,y)$, and we take graph coordinates over $V_0$.

Recall from Definition~\ref{def:graph} that a linear map $\mA\colon V_0\to V_0^\perp$ is the graph coordinates over $V_0$ of the subspace $V_{\mA}=\{u+\mA u:u\in V_0\}$. Since $(x,0,0,y)\in V_0^\perp$, this subspace contains $v_{x,y}$ if and only if $\mA e_3=(x,0,0,y)$. Thus, a subspace $V_{\mA}$ containing one of the lines $\R v_{x,y}$ is determined by two choices: the line itself, which prescribes $\mA$ on $e_3$, and the restriction of $\mA$ to $V_1$, which is free. Accordingly, for $x\in\Sigma$, $y\in\R^{n-\lceil s\rceil}$ and a linear map $\mathbf T\colon V_1\to V_0^\perp$, which we identify with its matrix in $\R^{(n-l)\times(l-1)}$ with respect to the coordinate bases of $V_1$ and $V_0^\perp$, let $\mA_{x,y,\mathbf T}\colon V_0\to V_0^\perp$ be the linear map given by
\[
 \mA_{x,y,\mathbf T}\,e_3=(x,0,0,y)
 \quad\text{and}\quad
 \mA_{x,y,\mathbf T}|_{V_1}=\mathbf T,
\]
and let $V(x,y,\mathbf T)=V_{\mA_{x,y,\mathbf T}}\in G(n,l)$. By construction, $V(x,y,\mathbf T)$ contains the line $\R v_{x,y}$, and hence lies in $\Bad_l(E)$.

Since $\mA_{x,y,\mathbf T}$ depends linearly and injectively on $(x,y,\mathbf T)$, and the graph chart over $V_0$ is bi-Lipschitz on compact sets (Section~\ref{sec:graph}), the map $(x,y,\mathbf T)\mapsto V(x,y,\mathbf T)$ is also bi-Lipschitz on compact sets. We therefore restrict $y$ and $\mathbf T$ to unit cubes, which does not change their dimensions; as $\Sigma$ is compact, $(x,y,\mathbf T)$ then ranges over the compact set $\Sigma\times[0,1]^{n-\lceil s\rceil}\times[0,1]^{(n-l)\times(l-1)}$. By \eqref{eq:product-cube}, this set has dimension $\dimH\Sigma+(n-\lceil s\rceil)+(l-1)(n-l)=l(n-l)+l+1-s$, and so does its image, which lies in $\Bad_l(E)$. Hence,
\[
 \dimH\Bad_l(E)\ge l(n-l)+l+1-s,
\]
as claimed.
\end{proof}

We end this section with the example for integer $s$ mentioned at the beginning.

\begin{example}\label{ex:integer}
Let $s$ be an integer with $l+1<s\le n$. For such $s$, the argument of Step~2 in the proof of Theorem~\ref{thm:sharpness} also works when the set $K$ from Step~1 is replaced by a planar set taken from Mattila's example \cite[Example~11.5]{MR3617376}, a Borel set $A\subset\R^2$ with $\Leb^2(\R^2\setminus A)=0$ whose projections onto all lines have empty interior. We only point out the differences.

First, choose a compact set $A'\subset A\cap[0,1]^2$ with $\Leb^2(A')>0$, so that $\dimH A'=2$, and let
\[
 E=A'\times[0,1]^{s-2}\times\{0\}^{n-s}\subset\R^2\times\R^{s-2}\times\R^{n-s}=\R^n.
\]
Then $E$ is compact, and \eqref{eq:product-cube} gives $\dimH E=2+(s-2)=s$.

Second, the lines $\R v_{x,y}$ are replaced by the lines in $U=\R^2\times\{0\}^{s-2}\times\R^{n-s}$, which form a family of dimension $\dim U-1=n+1-s$, as in Step~2. To see that these lines lie in $\Bad_1(E)$, let $v=(v',0,y)\in U$ be nonzero. For every $w=(w',w'',0)\in E$, we have $\langle w,v\rangle=\langle w',v'\rangle$. If $v'=0$, then the set $\{\langle w,v\rangle:w\in E\}$ is $\{0\}$. Otherwise, it is a dilate of the projection of $A'$ onto the line $\R v'$, identified with $\R$, and this projection has empty interior since $A'\subset A$. In both cases, the projection of $E$ onto $\R v$ has empty interior; that is, $\R v\in\Bad_1(E)$.

Third, let $e_1$ be the first coordinate vector of $\R^n$. In the dimension count at the end of Step~2, we use the vectors $(1,a,0,y)=e_1+(0,a,0,y)$, $a\in[0,1]$, $y\in[0,1]^{n-s}$, in place of $v_{x,y}=e_3+(x,0,0,y)$, and $V_0=\R e_1\oplus V_1$, where $V_1$ is an $(l-1)$-dimensional coordinate subspace of $\R^{s-2}$. The rest of the argument is unchanged and gives
\[
 \dimH\Bad_l(E)\ge l(n-l)+l+1-s.
\]
\end{example}

\begin{remark}\label{rem:noninteger}
The approach of Example~\ref{ex:integer} does not extend directly to noninteger $s$, because the lines in a subspace form a family of integer dimension. Indeed, suppose that $s$ is not an integer and that the cube in the definition of $E$ there is replaced by a compact set of dimension $s-2$ in $[0,1]^{\lceil s\rceil-2}$. Then the same argument applies to the lines in $\R^2\times\{0\}^{\lceil s\rceil-2}\times\R^{n-\lceil s\rceil}$, which form a family of dimension $n+1-\lceil s\rceil$, and gives only
\[
 \dimH\Bad_l(E)\ge l(n-l)+l+1-\lceil s\rceil.
\]
By contrast, in the proof of Theorem~\ref{thm:sharpness}, the lines $\R v_{x,y}$, $x\in\Sigma$, $y\in\R^{n-\lceil s\rceil}$, form a family of dimension $n+1-s$ even when $s$ is not an integer, because the set $\Sigma$ of Lemma~\ref{lem:mattila-example} has dimension $t=\lceil s\rceil+1-s$, which need not be an integer.
\end{remark}

\medskip

\noindent{\bf Statement of AI use:}
This paper continues the approach of our previous work \cite{HLS}. Our initial argument had a loss in the $L^2$--$L^\infty$ interpolation step. GPT-6 Astra suggested a truncation argument to remove this loss, which led to Lemma~\ref{lem:truncation} and to the exceptional-set estimate in Theorem~\ref{thm:exceptional}. GPT-6 Astra also contributed to the development of the sharpness examples in Section~\ref{sec:5}, which give the matching lower bound in Theorem~\ref{thm:sharpness}. We also used GPT-6 Astra for language editing and proofreading, and Claude for language editing and for checking the proofs. The authors have independently verified all mathematical statements and proofs and take full responsibility for the content of this paper.
\smallskip

\noindent {\bf Acknowledgment:}
The first author is supported by the MOE Taiwan-Caltech Fellowship during the conduct of this
research.  The second and third authors are supported by the National Science and Technology Council (NSTC) under Grant No.~111-2115-M-002-010-MY5.


\begin{thebibliography}{99}
\bibitem{MR0171896}
A.~S.~Besicovitch,
{\it On fundamental geometric properties of plane line-sets},
J. London Math. Soc. \textbf{39} (1964), 441--448.


\bibitem{BorgesEtAl}
T.~Borges, T.~Chan, M.~Chen, D.~Liu, Y.~Xi and Y.~Zhan,
{\it Restriction and Kakeya maximal estimates in $\R^4$},
{arXiv:2511.22824} (2025).

\bibitem{MR1097257}
J.~Bourgain,
{\it Besicovitch type maximal operators and applications to Fourier analysis},
Geom. Funct. Anal. \textbf{1} (1991), no.~2, 147--187.

\bibitem{MR0447949}
A.~C\'ordoba,
{\it The Kakeya maximal function and the spherical summation multipliers},
Amer. J. Math. \textbf{99} (1977), no.~1, 1--22.


\bibitem{MR0553579}
K.~J. Falconer, {\it Continuity properties of $k$-plane integrals and Besicovitch sets}, Math. Proc. Cambridge Philos. Soc. \textbf{87} (1980), no.~2, 221--226.

\bibitem{MR0673510}
K.~J.~Falconer, {\it Hausdorff dimension and the exceptional set of projections},
Mathematika \textbf{29} (1982), no.~1, 109--115.

\bibitem{MR2118797}
K.~J.~Falconer,
{\it Fractal geometry: mathematical foundations and applications},
2nd ed., John Wiley \& Sons, Inc., Hoboken, NJ, 2003.


\bibitem{MR3558147}
K.~J.~Falconer, J.~M.~Fraser and X.~Jin,
{\it Sixty years of fractal projections},
in Fractal geometry and stochastics V, 3--25,
Progr. Probab., 70, Birkh\"auser/Springer, Cham, 2015.


\bibitem{MR2081440}
E.~L. Grinberg and B. Rubin, {\it Radon inversion on Grassmannians via G\aa rding--Gindikin fractional integrals}, Ann. of Math. (2) \textbf{159} (2004), no.~2, 783--817.

\bibitem{MR4521046}
J.~Hickman, K.~M.~Rogers and R.~Zhang,
{\it Improved bounds for the Kakeya maximal conjecture
in higher dimensions},
Amer. J. Math. \textbf{144} (2022), no.~6, 1511--1560.

\bibitem{HLS}
G.-D.~Hong, C.-W.~Liang and C.-Y.~Shen,
{\it On the Peres--Schlag orthogonal projection problem and Kakeya-type sets},
{arXiv:2607.00366} (2026).

\bibitem{MR3868003}
N.~H.~Katz and J.~Zahl,
{\it An improved bound on the Hausdorff dimension of
Besicovitch sets in $\R^3$},
J. Amer. Math. Soc. \textbf{32} (2019), no.~1, 195--259.

\bibitem{MR4201413}
N.~H.~Katz and J.~Zahl, {\it A Kakeya maximal function estimate in four dimensions
using planebrushes},
Rev. Mat. Iberoam. \textbf{37} (2021), no.~1, 317--359.

\bibitem{MR0248779}
R.~Kaufman,
{\it On Hausdorff dimension of projections},
Mathematika \textbf{15} (1968), no.~2, 153--155.

\bibitem{MR0407248}
R.~Kaufman and P.~Mattila, {\it Hausdorff dimension and exceptional sets of linear transformations},
Ann. Acad. Sci. Fenn. Ser. A I Math. \textbf{1} (1975), no.~2, 387--392.

\bibitem{MR2954043}
J.~M.~Lee,
{\it Introduction to smooth manifolds},
2nd ed., Graduate Texts in Mathematics, 218, Springer, New York, 2013.

\bibitem{MR0063439}
J.~M.~Marstrand, {\it Some fundamental geometrical properties of plane sets of fractional dimensions},
Proc. London Math. Soc. (3) \textbf{4} (1954), 257--302.

\bibitem{MR0409774}
P.~Mattila, {\it Hausdorff dimension, orthogonal projections and intersections with planes},
Ann. Acad. Sci. Fenn. Ser. A I Math. \textbf{1} (1975), no.~2, 227--244.

\bibitem{MR2044636}
P.~Mattila, {\it Hausdorff dimension, projections, and the Fourier transform},
Publ. Mat. \textbf{48} (2004), no.~1, 3--48.

\bibitem{MR3617376}
P.~Mattila, {\it Fourier analysis and Hausdorff dimension},
Cambridge Studies in Advanced Mathematics, 150,
Cambridge Univ. Press, Cambridge, 2015.

\bibitem{OAI}
OpenAI,
{\it Local smoothing for the Euclidean wave equation},
preprint (2026),
\url{https://github.com/openai/math/blob/main/preprints/Local-smoothing-for-the-Euclidean-wave-equation-October-25-2026/paper.pdf}.

\bibitem{MR3145914}
T.~Orponen, {\it Slicing sets and measures, and the dimension of exceptional parameters},
J. Geom. Anal. \textbf{24} (2014), no.~1, 47--80.


\bibitem{MR1749437}
Y.~Peres and W.~Schlag, {\it Smoothness of projections, Bernoulli convolutions, and the dimension of exceptions},
Duke Math. J. \textbf{102} (2000), no.~2, 193--251.

\bibitem{MR1363209}
T.~H.~Wolff, {\it An improved bound for Kakeya type maximal functions},
Rev. Mat. Iberoamericana \textbf{11} (1995), no.~3, 651--674.
\end{thebibliography}
\end{document}